\documentclass[11pt]{amsart}
\usepackage{amsfonts}
\usepackage{amsmath}
\usepackage{tikz-cd}
\usepackage{combelow}
\usepackage{fancyhdr,amssymb}
\usepackage{amsthm}
\usepackage{arydshln}
\allowdisplaybreaks
\usepackage{ color, ulem}
\usetikzlibrary{arrows}
\usepackage{stmaryrd}
\usepackage{appendix}

\newcommand{\CH}{\mathsf {CH}}

\newcommand {\ch} {\mathsf{ch}}
\input xy
\xyoption {all}
\usepackage[hidelinks]{hyperref}

\DeclareMathOperator{\Hom}{Hom}
\DeclareMathOperator{\cO}{\mathcal{O}}
\DeclareMathOperator{\CO}{\mathcal{O}}
\DeclareMathOperator{\quot}{\mathsf{Quot}}
\DeclareMathOperator{\Quot}{\mathsf{Quot}}
\DeclareMathOperator{\quotd}{{\mathsf {Quot}}_{\it d}}

\DeclareMathOperator{\Coh}{\mathsf{Coh}}

\DeclareMathOperator{\CQ}{\mathcal {Q}}

\DeclareMathOperator{\CS}{\mathcal {S}}
\DeclareMathOperator{\CG}{\mathcal {G}}
\DeclareMathOperator{\BH}{\mathbb{H}}
\DeclareMathOperator{\BZ}{\mathbb{Z}}
\DeclareMathOperator{\BQ}{\mathbb{Q}}
\DeclareMathOperator{\BP}{\mathbb{P}}
\DeclareMathOperator{\Sym}{\mathrm{Sym}}
\DeclareMathOperator{\gr}{\mathrm{gr}}
\DeclareMathOperator{\pr}{\text {pr}}

\newcommand{\comment}[1]{}
\newtheorem{theorem}{Theorem}
\newtheorem {lemma}[theorem]{Lemma}

\newtheorem {corollary}[theorem]{Corollary}
\newtheorem {definition}[theorem]{Definition}

\newtheorem {proposition}[theorem]{Proposition}
\theoremstyle{definition}
\newtheorem {example}[theorem]{Example} 
\theoremstyle {definition}
\newtheorem {remark}[theorem]{Remark}

\newcommand{\wcomment}[1]{\textcolor{blue}{{\textnormal{W: #1}}}}

\begin{document}

\baselineskip=17.25pt
\title[On the cohomology of the Quot schemes of zero-dimensional quotients on curves]
{On the cohomology of the Quot schemes of zero-dimensional quotients on curves}
\author {Woonam Lim}
\address {Department of Mathematics, Yonsei University} 
\email {woonamlim@yonsei.ac.kr}
\author{Dragos Oprea}
\address{Department of Mathematics, University of California, San Diego}
\email {doprea@math.ucsd.edu}

\begin{abstract} We study various cohomological aspects of the Quot scheme of zero-dimensional quotients on a smooth projective curve. We prove a vanishing result involving only the Atiyah--Bott $a$ and $b$-classes, generalizing a result of Macdonald for symmetric products of curves, and we construct an additive basis consisting in monomials in the $a$, $b$, and $f$-classes. We also establish an analog of the $P=C$ phenomenon by identifying the perverse filtration induced by the support morphism with an explicit multiplicative filtration. As applications, we compute the graded dimensions of the subrings generated by the $a$-classes and by the $a$ and $b$-classes, as well as the perverse-refined Poincar\'e polynomials. 
\end{abstract}
\maketitle

\section{Introduction}

\subsection{Overview}

Let $C$ be a smooth complex projective curve of genus $g$, and let $\quot_{d}(V)$ denote the Quot scheme parameterizing rank $0$, degree $d$ quotients of a rank $r$ vector bundle $V$ over $C$: $$0\to S\to V \to Q\to 0,\quad \text{rank }Q=0, \quad \text{deg }Q=d\,.$$ The Quot scheme $\quot_{d}(V)$ is a smooth projective variety of dimension $dr$, which may be viewed as a higher rank analog of the symmetric product $C^{(d)}$ of the curve. Throughout the paper, we abbreviate $\quot_d=\quot_d(V)$, suppressing $V$ from the notation. 

A lot is known about the additive structure of the cohomology of $\quot_d$. For instance, the Poincar\'e polynomials of $\quot_d$ were derived in \cite{Bi, BFP, C, GL, R, St}. We have the following generating series
\begin{equation}\label{poly}\sum_{d=0}^{\infty} \sum_k q^d t^k \dim_{\mathbb Q} {\mathsf H}^k (\quot_d, \mathbb Q) = \frac{(1+qt)^{2g}(1+qt^3)^{2g} \cdots (1+qt^{2r-1})^{2g}}{(1-q)(1-qt^2)^2 \cdots (1-qt^{2r-2})^2 (1-qt^{2r})}.\end{equation} 
Recently, this formula has been categorified by a basis constructed via Nakajima-type operators \cite{MN}. There is also a different basis motivated by cohomological Hall algebra considerations \cite{JL}.

The cohomology ring of $\quot_{d}$ is multiplicatively generated by the Atiyah--Bott classes. These are the K\"unneth components of the Chern classes of the dual of the universal subsheaf $$\mathcal S\to \quot_d\times C.$$ 
We write $$c_k(\mathcal S^{\vee}) = a_k \otimes 1 +\sum_{m=1}^{2g} b_k^{m}\otimes \delta_m +  f_k\otimes \omega$$ where $\delta_1, \ldots, \delta_{2g}$ is a symplectic basis of $H^1(C, \mathbb Q)$ and $\omega$ is the class of a point. We have $$a_k\in \mathsf H^{2k} (\quot_d, \mathbb Q), \quad b_k^m \in \mathsf H^{2k-1}(\quot_d, \mathbb Q), \quad f_k\in \mathsf H^{2k-2}(\quot_d, \mathbb Q), \quad 1\leq k\leq r.$$ The relations among the Atiyah--Bott generators were studied in \cite {G, MG}. It is established there that the Mumford-type relations, given by the vanishing of the Chern classes of the tautological bundles beyond the rank, are complete in genus $0$. Conjecturally, the same is correct in higher genus. 

\subsection{Main results}

In this paper, we continue the study of the additive and multiplicative structures of the cohomology of $\Quot_d$ in terms of the Atiyah--Bott classes. 

The first main result constructs an additive basis for cohomology consisting of monomials in the $a$, $b$, and $f$-classes. For a monomial 
\[
\mathsf{M}=\prod_{k=1}^r a_k^{u_k}\prod_{(k,m)}(b_k^m)^{\epsilon_{k,m}}\prod_{k=2}^r f_k^{v_k},\quad u_k,v_k\geq 0,\ \epsilon_{k,m}\in \{0,1\},
\]
we define its length as 
\[
\ell({\mathsf M}):=\sum u_k+\sum \epsilon_{k,m}+\sum v_k. 
\]
Note that we always omit $f_1=d-\deg(V)$ in the monomials $\mathsf M$ we consider. 
\begin{theorem}\label{thm: monomial basis}
    The monomials in $a$, $b$, and $f$-classes of length at most $d$ form a basis of $\mathsf H^*(\Quot_d,\mathbb{Q})$.
\end{theorem}

We prove the above theorem using a result from \cite{JL}, especially the characterization of the cohomology $\mathsf {H}^*(\Quot_d,\BQ)$ in terms of the shuffle product. The resulting monomial basis is different from the bases constructed in \cite{JL} or \cite{MN}, see Section \ref{sec: comparing basis}. 

\begin{remark} Consider the moduli space $\mathfrak {Bun}^{s}_{2,L}$ of stable rank $2$ vector bundles over $C$ with fixed determinant $L$, $\deg L=1$. A monomial basis for $\mathsf H^*(\mathfrak {Bun}^{s}_{2,L}, \mathbb Q)$ in terms of the standard generators $\alpha, \beta, \psi_1, \ldots, \psi_{2g}$ was identified in \cite [Proposition 3.3]{KN}. See also \cite [Proposition 5.2]{ST2} and \cite [Section 4]{Z}. \end{remark}

The next results concern two subalgebras of $\mathsf H^*(\Quot_d,\BQ)$ defined as follows.

\begin{definition} We let $$\mathsf R^*(\quot_d)\subset \mathsf H^*(\quot_d, \mathbb Q)$$ be the $\mathbb Q$-subalgebra generated by $a$-classes. Similarly, $$\mathsf S^*(\quot_d)\subset \mathsf H^*(\quot_d, \mathbb Q)$$ is the $\mathbb Q$-subalgebra generated by $a$-classes and $b$-classes. \end{definition}

We show that the subalgebra generated by $a$-classes takes a particularly simple form. 

\begin{theorem} \label{t9} 
The ring $\mathsf R^*(\quot_d)$ is isomorphic to the graded ring $$\mathbb Q[x_1, \ldots, x_r] / (x_1, \ldots, x_r)^{d+1}, \quad \deg x_i= 2i.$$ We have $$\sum_{d=0}^{\infty}\sum_k q^d t^k \dim_{\mathbb Q} \mathsf R^{k}(\quot_d)=\frac{1}{(1-q)(1-qt^2) \cdots (1-qt^{2r})}.$$ 
\end{theorem} 

We prove a similar result for the subring generated by the $a$ and $b$-classes.  

\begin{theorem} \label{t10} 
We have $$\sum_{d=0}^{\infty}\sum_k q^d t^k \dim_{\mathbb Q} \mathsf S^{k}(\quot_d)=\frac{(1+qt)^{2g}(1+qt^3)^{2g} \cdots (1+qt^{2r-1})^{2g}}{(1-q)(1-qt^2) \cdots (1-qt^{2r})}.$$ 
\end{theorem} 

\noindent In fact, our arguments also give a presentation of $\mathsf S^*(\Quot_d)$ as a quotient of the super algebra  
$$\mathbb Q[x_1, \ldots, x_r] \otimes \bigwedge [y_1^1, \ldots, y_1^{2g}, \ldots, y_{r}^1, \ldots, y_r^{2g}], \quad \deg x_i= 2i,\quad \deg y_i^m=2i-1,$$ 
by the ideal generated by the relations spelled out in Proposition \ref{ab}.

Both Theorems \ref{t9} and \ref{t10} require an understanding of the relations among $a$ and $b$-classes, as well as the linear independence established in Theorem \ref{thm: monomial basis}. Proposition \ref{ab} gives a set of relations that only involves $a$ and $b$-classes, which can be viewed as a generalization of a result of Macdonald \cite [Theorem 6.3 (ii)]{Mac} for the symmetric products $C^{(d)}$. This is proven by exploiting the inductive structure of the Quot schemes $\Quot_d$ as the degree $d$ increases, given by Hecke modifications at a point. This idea already appears in the recent work \cite {G, MG, JL}, but isolating relations that involve only the $a$ and $b$-classes requires several additional combinatorial considerations. 

\begin{remark}
One motivation for studying the ring $\mathsf R^*(\quot_d)$ comes from the analogy with the moduli of bundles over curves. The Atiyah--Bott classes also make sense for the moduli stack $\mathfrak {Bun}_{r, d}$ of rank $r$ vector bundles of degree $d$. Atiyah--Bott \cite {AB} showed that these classes freely generate the cohomology ring
$$\mathsf H^*(\mathfrak {Bun}_{r,d}, \mathbb Q) = \mathbb Q[a_1, \ldots, a_r] \otimes \bigwedge [b_1^1, \ldots, b_1^{2g}, \ldots, b_{r}^1, \ldots, b_r^{2g}] \otimes \mathbb Q[f_2, \ldots, f_r].$$

On the other hand, for the fine moduli scheme $\mathfrak {Bun}^{s}_{r, L}$ of rank $r$ stable bundles with fixed determinant $L$, with $\gcd(r, \deg L)=1$, let $\mathsf R^*(\mathfrak {Bun}^{s}_{r, L})$ be the $\mathbb Q$-subalgebra generated by the normalized $a$-classes. For $g\geq 2$, it is proven in \cite [Theorem 7]{EK} that 
$$\mathsf R^{>2r(r-1)(g-1)}(\mathfrak {Bun}^{s}_{r, L})=0,\quad \mathsf R^{2r(r-1)(g-1)}(\mathfrak {Bun}^{s}_{r, L})\neq 0.$$

\end{remark}
\begin{remark} In the recent work \cite {Ra}, it is shown that the Virasoro constraints \cite {BLM} can be used to express integrals of $a, b, f$-classes on $\quot_d$ in terms of integrals involving only $a$ and $b$-classes.\footnote{The article \cite {Ra} only considers Quot schemes of quotients of positive rank, but the same argument works in the case of zero dimensional quotients.} This provides further motivation for studying the ring $\mathsf S^*(\quot_d)$. 
\end{remark}

Finally, we explain a result regarding the perverse filtration induced from the support morphism
\[
\mathsf {s}:\Quot_d\to C^{(d)},\quad [V\twoheadrightarrow Q]\ \mapsto\ \textnormal{supp}(Q).
\] 
We refer the reader to \cite{dCM} for a comprehensive treatment of the perverse filtration. Fibers of the support morphism are irreducible of dimension $(r-1)d$ by \cite[Proposition 6.1]{GS}, so the perverse filtration $P_\bullet \mathsf H^*(\Quot_d,\BQ)$ lies in the range $\bullet\in [0,2(r-1)d]$. (The indexing convention we are using is dictated by equation \eqref{eq: perverse convention} below.) 

We may also consider the Chern filtration $C_\bullet \mathsf {H}^*(\Quot_d,\BQ)$ defined as the smallest multiplicative filtration such that \begin{equation}\label{eq: Chern filrtaion using abf.}
    a_k,\ b_k^m,\ f_k\in C_{k-1}\mathsf H^*(\Quot_d,\BQ),\quad 1\leq k\leq r,\ 1\leq m\leq 2g. 
\end{equation}
The next result identifies the two filtrations and computes the refined Poincar\'e polynomials. 

\begin{theorem}\label{thm: perverse filtration}
In the above setting, we have
    $$C_i \mathsf H^*(\Quot_d,\BQ)= P_{2i} \mathsf H^*(\Quot_d,\BQ) = P_{2i+1} \mathsf H^*(\Quot_d,\BQ). 
    $$
In particular, the perverse filtration of $\Quot_d$ is multiplicative with respect to the cup product. Furthermore, the generating series of perverse-refined Poincar\'e polynomials is given by
\[
\sum_{d=0}^{\infty} \sum_k \sum_i q^d t^k u^i \dim_{\mathbb Q} \gr^P_{i}{\mathsf H}^k (\quot_d, \mathbb Q) = \prod_{j=0}^{r-1}\frac{(1+qt^{2j+1}u^{2j})^{2g}}{(1-qt^{2j}u^{2j})(1-qt^{2j+2}u^{2j})}.
\]
\end{theorem}

There is a third filtration $F_\bullet$ introduced in \cite{JL} which we identify with the Chern filtration in Corollary \ref{cor:coincide}. In fact, we prove the above theorem for the $F$-filtration. We show in Proposition \ref{prop: associated graded} that the dimensions of the graded pieces of the $F$-filtration are given by the same generating series as above (up to halving the exponents of $u$). In particular, this implies a certain symmetry of the $F$-filtration. A standard argument then reduces the proof to showing that $F_i \mathsf H^*(\Quot_d,\BQ)\subseteq P_{2i} \mathsf H^*(\Quot_d,\BQ)$. This inclusion is proven using the Lefschetz decomposition and the explicit characterization of the perverse filtration in terms of an ample class on the base  \cite{dCM}.

\begin{remark}
Theorem \ref{thm: perverse filtration} can be seen as an analog of the $P=C$ conjecture \cite{KPS, KLMP, PSSZ} in the setting of zero-dimensional Quot schemes on curves. The original conjecture concerns the moduli spaces of one-dimensional sheaves on surfaces. Note that the $P=C$ conjecture is in turn motivated by the celebrated $P=W$ conjecture of \cite{dCHM}, which is proven in \cite{MS, HMMS, MSY}. We also refer the reader to \cite[Theorem 1.1]{JN} for a closely related $P=F$ type result in the setting of cohomological Hall algebra of quivers.
\end{remark}

\subsection {Acknowledgements.} We thank Shivang Jindal, Alina Marian and Shubham Sinha for conversations related to Quot schemes on curves, and we thank Miguel Moreira and Weite Pi for discussions related to the $P=C$ conjecture. WL is supported by the Yonsei University Research Fund of 2025-22-0439, the POSCO Science Fellowship of POSCO TJ Park Foundation, and NRF grant funded by the Korean government (MSIT) (RS-2025-00514643). 
\vskip.1in
\noindent {\bf Disclosure of AI use.} ChatGPT and Mathematica assisted with algebraic computations pertaining to Lemma \ref{l7} for low values of $|{\mathsf S}|, |{\mathsf T}|$. ChatGPT also suggested using the primitive decomposition in the proof of Theorem \ref{thm: perverse filtration}, and assisted with proofreading and minor editorial revisions. The mathematical statements and the proofs were otherwise developed by the authors. 

\section{The vanishing result} 

We prove a vanishing result in the cohomology of $\quot_d(V)$ through a recursive study of the Atiyah--Bott generators. The main point is the identification of the precise form of the relevant relations. Theorems \ref{t9} and \ref{t10} follow from here with the aid of the monomial basis which will be constructed in Section \ref{sec: monomial basis}.

\subsection {The geometry of nested Quot schemes}\label{sec: nested} 
The material below is by now standard. For instance, it has been used in \cite {K, G, MG, MN, JL}. The Quot schemes $\quot_d$ have an inductive structure captured by the following diagram
\[
\begin{tikzcd}
\quot_{d,d+1} \arrow[r,"q"] \arrow[d,"{\pi\,=\,(p,\alpha)}"'] & 
 \quot_{d+1}. \\ \quot_d\times C & 
\end{tikzcd}
\] Here, the nested Quot scheme $\quot_{d,d+1}$ parametrizes tuples $(0\to \widetilde S\stackrel{x}{\to} S\to V),$ with $\widetilde S$ and $S$ having colengths $d+1$ and $d$ in $V$ respectively, and $S/\widetilde S$ supported at $x$. We note the following three morphisms: 
\begin{itemize}
\item $p:\quot_{d, d+1}\to \quot_d$ records the subsheaf $0\to S\to V,$ 
\item $q:\quot_{d, d+1}\to \quot_{d+1}$ records the subsheaf $0\to \widetilde S\to V,$
\item $\alpha:\quot_{d, d+1}\to C$ records the point $x\in C$.  
\end {itemize}

Consider the morphism $$\alpha\times 1: \quot_{d, d+1} \times C \to C\times C.$$ We write $\Delta$ for the diagonal on $C\times C$, and $\Gamma = (\alpha\times 1)^*\Delta$ for its pullback. Clearly $\Gamma$  is just the graph of $\alpha: \quot_{d, d+1}\to C$. We let $$\iota: \quot_{d, d+1} \to \quot_{d, d+1} \times C$$ denote the corresponding closed immersion. 

The morphism $\pi$ has the structure of a projective bundle $$\quot_{d,d+1}=\mathbb P(\mathcal S),$$ where $\mathcal S\to \quot_d \times C$ is the universal subsheaf, and the projectivization parametrizes length $1$ {\it quotients}. We let $\mathcal L$ denote the tautological quotient, and write $z = c_1(\mathcal L)$. In fact, letting $\widetilde {\mathcal S}\to \quot_{d+1}\times C$ be the universal subsheaf, we have an exact sequence \begin{equation}\label{exs1}0\to (q\times 1)^*\widetilde {\mathcal S}\to (p\times 1)^*\mathcal S\to \iota_*\mathcal L\to 0\end{equation} over $\quot_{d, d+1}\times C.$ 

We moreover have an exact sequence \begin{equation}\label{exs2}0\to \pr^*\mathcal L (-\Gamma)\to \pr^*\mathcal L\to \iota_*\mathcal L\to 0,\end{equation} where $\pr: \quot_{d, d+1} \times C\to \quot_{d, d+1}$ is the projection. Taking Chern classes in \eqref{exs1} and \eqref{exs2}, we find \begin{align*}(q\times 1)^*c(\widetilde {\mathcal S}) &= \frac{(p\times 1)^*c(\mathcal S)}{c(\iota_*\mathcal L)} =\frac{(p\times 1)^*c(\mathcal S)}{\pr^*c(\mathcal L)} \cdot c(\pr^*\mathcal L(-\Gamma))\\ &=(1+(p\times 1)^*c_1(\mathcal S)+\ldots+(p\times 1)^*c_r(\mathcal S))\cdot \frac{1+z - \Gamma}{1+z}.\end{align*} From here, we see that on $\quot_{d, d+1}\times C$, we have \begin{equation}\label{q1}(q\times 1)^*c_k(\widetilde {\mathcal S}^{\vee}) = (p\times 1)^*c_k(\mathcal S^{\vee}) + \sum_{i+j=k-1} (p\times 1)^* c_i(\mathcal S^{\vee})  \cdot z^j \cdot (\alpha\times 1)^*\Delta.\end{equation} 

We let $\delta^1, \ldots, \delta^{2g}$ be the dual basis of $\delta_1, \ldots, \delta_{2g}$, so that 
\begin{equation}\label{eq: dual basis}
    \delta^m=\begin{cases} \delta_{g+m}, & 1\leq m\leq g,\\  - \delta_{m-g}, & g+1\leq m\leq 2g.
    \end{cases}
\end{equation}
Thus, $\delta_m \delta^m=\omega$. Note that $$\Delta = 1\otimes \omega + \omega \otimes 1 + \sum_{m=1}^{2g} \delta^m \otimes \delta_m.$$ 

We let $\widetilde {a}_k, \widetilde {b}_k^m, \widetilde {f}_k$ denote the Atiyah--Bott classes on $\quot_{d+1}.$ The above identity \eqref{q1} implies \begin{equation}\label{q2}q^*\widetilde {a}_k=p^*a_k+ z^{k-1} \cdot \widehat {\omega} + \sum_{i+j=k-1,\,\, i>0} p^*a_i \cdot z^j \cdot \widehat {\omega},\end{equation} where $\,\widehat{}\,$ denotes the pullback of classes under $\alpha$. For example, $\widehat {\omega}$ is the pullback of the class of a point. Similarly, \begin{equation}\label{q3}q^*\widetilde {b}_k^m = p^*b_k^m + \sum_{i+j=k-1} p^* b_i^m \cdot z^j \cdot \widehat {\omega}+z^{k-1}\cdot \widehat \delta^{m} + \sum_{i+j=k-1, \,\, i>0} p^*a_i \cdot z^j \cdot \widehat \delta^{m}.\end{equation}

\vskip.1in

\subsection {Relations in the \texorpdfstring{$a$}{a} and \texorpdfstring{$b$}{b}-classes} To write the relations involving $a$ and $b$-classes, we need to introduce suitable notation. We let $\mathsf K$ denote a collection of indices from $\{1, 2, \ldots, r\}$, with repetitions allowed, and we set $$\mathsf A[\mathsf K]=\prod_{k\in \mathsf K} a_k.$$ By convention, $|\mathsf K|$ counts the members of $\mathsf K$ with repetitions. For $\mathsf S=\{s_1, \ldots, s_k\}$ an ordered collection of {\it distinct} indices in $\{1, \ldots, r\}$, we set $$\mathsf B^m [\mathsf S] = b^m_{s_1}\cdots b^m_{s_k}.$$ The reader may wish to think the elements in $\mathsf S$ are ordered increasingly, but in Lemma \ref{l7} below it is more convenient to think of arbitrary orders. Changing the order in $\mathsf S$ amounts to changing the sign of $\mathsf B^m[\mathsf S]$ accordingly. By convention, $\mathsf B^m[\emptyset]=1.$

We wish to multiply monomials in $b$-classes of the form $$\mathsf B^1 [\mathsf S_1]\cdots \mathsf B^{2g}[\mathsf S_{2g}].$$ The key idea is that some (but not necessarily all) of the pairs of the form $b_p^m b_q^{m+g}$ should be replaced by $a_{p+q-1}$ for $p\in \mathsf S_m, q\in \mathsf S_{m+g}$, with the convention $a_k=0$ for $k>r$. To make this precise, 
we introduce a certain modification of monomials in $b$-classes for which we can control the inductive step on $d$. 

\begin{definition} Let $\mathsf S, \mathsf T$ be two ordered subsets of $\{1, 2, \ldots, r\}$ and $1\leq m\leq g$.  We define \begin{equation}\label{xmxm}\mathsf X^m[\mathsf S, \mathsf T]=\sum_{\mathsf P\subset \mathsf S,\,\, \mathsf Q\subset \mathsf T, \,\,|\mathsf P|=|\mathsf Q|} (-1)^{\sigma_{\mathsf S, \mathsf T} (\mathsf P, \mathsf Q)} \cdot \mathsf B^m[\mathsf S\smallsetminus \mathsf P] \cdot \mathsf B^{m+g} [\mathsf T\smallsetminus \mathsf Q] \cdot \mathsf A[\mathsf P, \mathsf Q].\end{equation}\end{definition} Note that the subsets $\mathsf P, \mathsf Q$  also inherit natural orderings from $\mathsf S, \mathsf T$. In the above expression, 
\begin{itemize}
\item for two ordered sets $\mathsf P, \mathsf Q$ with $|\mathsf P|=|\mathsf Q|$, we set 
$$\mathsf A[\mathsf P, \mathsf Q] = \det \left (a_{p+q-1}\right)_{p\in \mathsf P,\, q\in \mathsf Q}.$$ (If $p+q-1>r$, we have $a_{p+q-1}=0$. We also set $\mathsf A[\emptyset, \emptyset]=1.$) The ordering of $\mathsf P$ and $\mathsf Q$ is important here to fix the sign of the determinant. 
\item if $|\mathsf P|=|\mathsf Q|=k$, we set \begin{align*} \sigma_{\mathsf S, \mathsf T} (\mathsf P, \mathsf Q)={\binom{k}{2} +k |\mathsf S|+\sum_{p \in \mathsf P} \mathsf {pos}_{\mathsf S}(p) + \sum_{q \in \mathsf Q}\mathsf {pos}_{\mathsf T}(q)},\end{align*} where $\mathsf {pos}_{\mathsf S}(p)$ indicates the position of $p$ in the ordered set $\mathsf S$.

 \end{itemize} For example, if $\mathsf S, \mathsf T$ are singletons, we have $$\mathsf X^m\left[s, t\right] =b_s^m b_t^{m+g} - a_{s+t-1}.$$ The expressions get more complicated if $\mathsf S, \mathsf T$ increase in size. For instance, if $$\mathsf S=\{s<s'\},\quad \mathsf T=\{t< t'\},$$ then $$\mathsf X^m [\mathsf S, \mathsf T] = b_{s}^m b_{s'}^m b_t^{m+g} b_{t'}^{m+g} + b_{s}^m b^{m+g}_t a_{s'+t'-1}+ b_{s'}^m b^{m+g}_{t'} a_{s+t-1}-b_{s}^m b_{t'}^{m+g} a_{s'+t-1}-b_{s'}^m b_{t}^{m+g} a_{s+t'-1}$$ $$-a_{s+t-1}a_{s'+t'-1}+a_{s+t'-1}a_{s'+t-1}.$$

We have the following generalization of \cite [Theorem 6.3 (ii)]{Mac}, which corresponds to the symmetric product of $C$ and $r=1$. For $r=1$, the sets $\mathsf S, \mathsf T$ have at most $1$ element, but in general they could be larger, making the combinatorics more complicated. 

\begin{proposition}\label{ab} For any collection $\mathsf K$ and any ordered subsets $\mathsf S_1, \mathsf T_1, \ldots, \mathsf S_g, \mathsf T_g$ of $\{1, 2, \ldots, r\}$, we have $$\mathsf A[\mathsf K] \cdot \prod_{m=1}^{g} \mathsf X^m[\mathsf S_m, \mathsf T_m] =0$$ whenever $|\mathsf K|+\sum_{m=1}^{g}(|\mathsf S_m|+|\mathsf T_m|)>d.$
\end{proposition}

\proof The proof will be by induction on $d$, the case $d=0$ being trivial. As before, we let $\widetilde {a}_k, \widetilde {b}_k^m$ be the Atiyah--Bott classes on $\quot_{d+1}$, and let $\widetilde {\mathsf A}[\mathsf K]$ and $\widetilde{\mathsf X}^m[\mathsf S, \mathsf T]$ denote the expressions they define on $\quot_{d+1}$. 

Equation \eqref{q2} implies that on $\quot_{d, d+1}$, we have \begin{equation}\label{q22}q^*\widetilde {a}_k=p^*a_k+ \Phi_k \cdot \widehat {\omega},\end{equation} where we recall $\widehat {\omega}$ denotes the pullback of the class of a point under $\alpha$. We set \begin{equation}\label{phik}\Phi_k=z^{k-1}+\sum_{\substack{i+j=k-1\\ i>0}} p^*a_i \cdot z^j=z^{k-1} + \text{ terms involving }a_1, \ldots, a_{k-1}, \quad \Phi_k\in \mathsf H^*(\Quot_{d, d+1}).\end{equation} Similarly, by \eqref{q3}, on $\quot_{d, d+1}$ we have \begin{equation}\label{q33}q^*\widetilde {b}_k^m = p^*b_k^m + \sum_{i+j=k-1} p^* b_i^m \cdot z^j \cdot \widehat {\omega}+\Phi_k \cdot \widehat \delta^{m}.\end{equation}

From \eqref{q22}, we immediately see that \begin{equation}\label{ak} q^*\widetilde{\mathsf A}[\mathsf K]=p^*\mathsf A[\mathsf K] + \sum_{k\in \mathsf K} p^*\mathsf A\left[\mathsf K\smallsetminus \{k\}\right] \cdot \Phi_k \cdot \widehat {\omega}.\end{equation}
We need a similar result for the classes $\mathsf X^m$. This is somewhat cumbersome, so the reader may prefer to focus on the general form of the expressions.

\begin{lemma}\label{l7} We have 
\begin{equation}\label{key}q^*\widetilde{\mathsf X}^m [\mathsf S, \mathsf T]= p^* \mathsf X^m[\mathsf S, \mathsf T] + \mathsf Y^m [\mathsf S, \mathsf T] \cdot \widehat \delta^m +\mathsf Y^{m+g} [\mathsf S, \mathsf T] \cdot \widehat \delta^{m+g} + \mathsf Z^m [\mathsf S, \mathsf T] \cdot \widehat {\omega}.\end{equation} Here, we set \begin{equation}\label{ym}\mathsf Y^m[\mathsf S, \mathsf T] = (-1)^{ |\mathsf S|+ |\mathsf T|} \cdot \sum_{s\in \mathsf S} (-1)^{\mathsf{pos}_{\mathsf S}(s) } \cdot p^*\mathsf X^m[\mathsf S \smallsetminus \{s\}, \mathsf T] \cdot \Phi_s,\end{equation} $$\mathsf Y^{m+g}[\mathsf S, \mathsf T] = (-1)^{ |\mathsf T|}\cdot \sum_{t\in \mathsf T} (-1)^{\mathsf{pos}_{\mathsf T}(t) } \cdot p^*\mathsf X^m[\mathsf S, \mathsf T\smallsetminus \{t\}] \cdot \Phi_t.$$ 
Moreover, 
\begin{align}\label{zm}\mathsf Z^m[\mathsf S, \mathsf T] &= \sum_{s\in \mathsf S}\sum_{i=1}^{s-1} p^*\mathsf X^m[\mathsf S_{s\to i}, \mathsf T] \cdot z^{s-i-1} + \sum_{t\in \mathsf T}\sum_{j=1}^{t-1} p^*\mathsf X^m[\mathsf S, \mathsf T_{t\to j}] \cdot z^{t-j-1}\\&- (-1)^{|\mathsf S|} \cdot \sum_{s\in \mathsf S, \,\,t\in \mathsf T} (-1)^{\mathsf {pos}_{\mathsf S}(s)+\mathsf {pos}_{\mathsf T} (t)} \cdot p^*\mathsf X^m [\mathsf S\smallsetminus \{s\}, \mathsf T\smallsetminus \{t\}] \cdot \Psi_{s, t}\nonumber\end{align} for 
$$\Psi_{s, t}=\sum_{k=1}^{s+t-2} p^*a_k \cdot z^{s+t-2-k}+\sum_{i=1}^{s-1}\sum_{j=1}^{t-1} p^*(a_i a_j)\cdot z^{s+t-2-i-j}.$$
\end{lemma} 

For the first terms in $\mathsf Z^m$, the notation $\mathsf S_{s\to i}$ means the ordered set obtained from $\mathsf S$ by removing the element $s\in \mathsf S$ and replacing it by $i$, placing $i$ in the position formerly occupied by $s$. If $i\in \mathsf{S}$, then the set $\mathsf S_{s\to i}$ does not consist of distinct indices. In this case, we interpret $\mathsf X^m[\mathsf S_{s\to i},\mathsf T]=0$. This convention is consistent\footnote{To see this, note that $\mathsf S_{s\to i}$ contains the value $i$ in two different positions. If $\mathsf P$ selects none or both instances of $i$, the corresponding terms in \eqref{xmxm} vanish since either $\mathsf B^m[\mathsf S_{s\to i}\smallsetminus \mathsf P]=0$ or $\mathsf A[\mathsf P, \mathsf Q]=0$. For the remaining cases, the terms in \eqref{xmxm} come in pairs with opposite signs, depending on which instance of $i$ belongs to $\mathsf P$.} with equation \eqref{xmxm}. 

The fact that $\mathsf Y^m$ belongs to the ideal generated by the $\mathsf X^m$'s, and that $\mathsf \Psi_{s, t}$ belongs to the ideal generated by the $a$-classes is exactly what makes the inductive argument go through. This is also what dictates the shape of the expressions $\mathsf X^m[\mathsf S, \mathsf T]$ introduced in \eqref{xmxm}. 
\vskip.1in
Assuming Lemma \ref{l7}, we now explain the inductive step $d\to d+1$ needed to establish Proposition \ref{ab}. Let $|\mathsf K|+\sum_{m=1}^{g}(|\mathsf S_m|+|\mathsf T_m|)>d+1.$ To show $$\widetilde {\mathsf A}[\mathsf K] \cdot \prod_{m=1}^{g} \widetilde{\mathsf X}^m[\mathsf S_m, \mathsf T_m] =0$$ on $\quot_{d+1}$,
 it suffices to establish that $$q^*\widetilde{\mathsf A}[\mathsf K] \cdot \prod_{m=1}^{g}q^*\widetilde{ \mathsf X}^m[\mathsf S_m, \mathsf T_m] =0$$ on $\quot_{d, d+1}.$ This is because $q_* q^*=(d+1)\cdot {\bf 1}$, so $q^*$ is injective in cohomology. We use equations \eqref{ak} and \eqref{key} and analyze the terms of the product. 
For instance, keeping the main terms in \eqref{ak} and \eqref{key}, we obtain the contribution $$p^* \mathsf A[\mathsf K]\cdot p^*\prod_{m=1}^{g}\mathsf X^m[\mathsf S_m, \mathsf T_m]$$ which vanishes on $\quot_d$ by induction. On the other hand, if we pick the error term in \eqref{ak}, the class $\widehat {\omega}$ from that term implies that we must select only main terms in \eqref{key} for all $m$. Hence we obtain the contribution $$p^*\mathsf A[\mathsf K\smallsetminus \{k\}]\cdot 
p^*\prod_{m=1}^{g}\mathsf X^m[\mathsf S_m, \mathsf T_m]\cdot \Phi_k\cdot \widehat {\omega}.$$ This also vanishes by induction on $\quot_d$. Now, the error terms in \eqref{key} for different values of $m$ multiply to $0$ because of the curve components $\widehat \delta^m$ and $\widehat {\omega}$. It follows that the only cross terms we still need to consider are: 
$$p^* \mathsf A[\mathsf K]\cdot p^*\prod_{m\neq n}\mathsf X^m[\mathsf S_m, \mathsf T_m]\cdot \mathsf Y^n[\mathsf S_n, \mathsf T_n], \quad 
p^* \mathsf A[\mathsf K]\cdot p^*\prod_{m\neq n}\mathsf X^m[\mathsf S_m, \mathsf T_m]\cdot \mathsf Y^{n+g}[\mathsf S_n, \mathsf T_n],$$  $$p^* \mathsf A[\mathsf K]\cdot p^*\prod_{m\neq n}\mathsf X^m[\mathsf S_m, \mathsf T_m]\cdot \mathsf Z^n[\mathsf S_n, \mathsf T_n].$$ 
Each of these vanishes by induction on $\quot_d$. For the first two cross terms we use the expression \eqref{ym}; the term $\mathsf Y^n[\mathsf S_n, \mathsf T_n]$ can be expressed in terms of $\mathsf X^n[\mathsf S_n\smallsetminus \{s\}, \mathsf T_n]$, and by induction on $\quot_d$ we have 
$$p^* \mathsf A[\mathsf K]\cdot p^*\prod_{m\neq n}\mathsf X^m[\mathsf S_m, \mathsf T_m]\cdot p^*\mathsf X^n[\mathsf S_n\smallsetminus \{s\}, \mathsf T_n]=0.$$ For the cross term $$p^* \mathsf A[\mathsf K]\cdot p^*\prod_{m\neq n}\mathsf X^m[\mathsf S_m, \mathsf T_m]\cdot \mathsf Z^n[\mathsf S_n, \mathsf T_n],$$ we use \eqref{zm}. In the expression for $\mathsf Z^n[\mathsf S_n, \mathsf T_n]$ we have contributions from $$\mathsf X^n[\mathsf S'_n, \mathsf T_n], \quad \mathsf X^n[\mathsf S_n, \mathsf T'_n], \quad |\mathsf S'_n|=|\mathsf S_n|, \quad |\mathsf T'_n|=|\mathsf T_n|$$ for which induction is immediate, or contributions of the form $$p^*\mathsf X^n[\mathsf S_n\smallsetminus \{s\}, \mathsf T_n\smallsetminus \{t\}]\cdot \Psi_{s, t}.$$ Here, the loss of two elements in $\mathsf X^n$ is compensated by the presence of the $a$-terms in $\Psi_{s, t}$, so the induction still applies. \qed 
\vskip.1in
\noindent {\it Proof of Lemma \ref{l7}.} We now prove \eqref{key} by direct calculation, keeping track of terms judiciously. By definition, we have \begin{align}\label{df} q^*\widetilde{\mathsf X}^m [\mathsf S, \mathsf T]&=\sum_{\mathsf P\subset \mathsf S,\,\, \mathsf Q\subset \mathsf T, \,\,|\mathsf P|=|\mathsf Q|} (-1)^{\sigma_{\mathsf S, \mathsf T} (\mathsf P, \mathsf Q)} \cdot q^*\widetilde{\mathsf B}^m[\mathsf S\smallsetminus \mathsf P] \cdot q^*\widetilde{\mathsf B}^{m+g} [\mathsf T\smallsetminus \mathsf Q] \cdot q^*\widetilde{\mathsf A}[\mathsf P, \mathsf Q] .\end{align} Certainly, using equations \eqref{q22} and \eqref{q33}, this expression has the shape  $$p^* \mathsf X^m + \mathsf Y^m  \cdot \widehat \delta^m +\mathsf Y^{m+g}\cdot \widehat \delta^{m+g} + \mathsf Z^m \cdot \widehat {\omega}.$$ We need to identify the terms $\mathsf X^m, \mathsf Y^m, \mathsf Y^{m+g}, \mathsf Z^m$ precisely and match them with the expressions in Lemma \ref{l7}. 

To find $\mathsf X^m$, we examine the expression \eqref{df} using equations \eqref{q22} and \eqref{q33}. We must select only terms that contain no $\widehat \delta$'s and $\widehat {\omega}$'s. Thus in the product 
$$q^*\widetilde{\mathsf B}^m[\mathsf S\smallsetminus \mathsf P] \cdot q^*\widetilde{\mathsf B}^{m+g} [\mathsf T\smallsetminus \mathsf Q] \cdot q^*\widetilde{\mathsf A}[\mathsf P, \mathsf Q]$$
we can replace $$q^*\widetilde a_k\mapsto p^*a_k, \quad q^*\widetilde b_k^m\mapsto p^*b_k^m.$$ This yields $$\mathsf X^m= \sum_{\mathsf P\subset \mathsf S,\,\, \mathsf Q\subset \mathsf T, \,\,|\mathsf P|=|\mathsf Q|} (-1)^{\sigma_{\mathsf S, \mathsf T} (\mathsf P, \mathsf Q)} \cdot {\mathsf B}^m[\mathsf S\smallsetminus \mathsf P] \cdot {\mathsf B}^{m+g} [\mathsf T\smallsetminus \mathsf Q] \cdot {\mathsf A}[\mathsf P, \mathsf Q] =\mathsf X^m[\mathsf S, \mathsf T].$$ 

For the contribution $\mathsf Y^m$, the reasoning is similar. First, we must select the terms $p^*a_k$ in \eqref{q22} since the other terms contain $\widehat {\omega}$. 
From equation \eqref{q33}, we must select the terms $p^*b_k^m,$ with exactly one exception $\Phi_k\cdot \widehat \delta^m.$ Thus $q^*\widetilde{\mathsf B}^m[\mathsf S\smallsetminus \mathsf P]$ can be replaced by $$\sum_{s\in \mathsf S\smallsetminus \mathsf P} \pm\, p^*\mathsf B^m[\mathsf S\smallsetminus \mathsf P\smallsetminus \{s\}] \cdot \Phi_s \cdot \widehat \delta^m.$$ The sign is due to the graded tensor multiplication and will be shortly specified. To ease notation, we henceforth suppress the pullbacks by $p$. This leads to the expression 
\begin{align*}\mathsf Y^m=&\sum_{\substack{\mathsf P\subset \mathsf S,\,\, \mathsf Q\subset \mathsf T\\|\mathsf P|=|\mathsf Q|}}\,\sum_{s\in \mathsf S\smallsetminus \mathsf P}  (-1)^{\sigma_{\mathsf S, \mathsf T} (\mathsf P, \mathsf Q)} \cdot (-1)^{\mu} \cdot \mathsf B^m[\mathsf S\smallsetminus \mathsf P\smallsetminus \{s\}] \cdot \Phi_s  \cdot {\mathsf B}^{m+g} [\mathsf T\smallsetminus \mathsf Q] \cdot {\mathsf A}[\mathsf P, \mathsf Q].\end{align*} 
The precise sign $$\mu=|\mathsf S\smallsetminus \mathsf P| - \textsf{pos}_{\mathsf S\smallsetminus \mathsf P}(s) + |\mathsf T\smallsetminus \mathsf Q|$$ is due to the $\widehat \delta^m$-term and the fact that the $b$'s are odd. It accounts for the necessary swaps needed to bring $\widehat \delta^m$ to the last spot. By direct computation $$\mu=|\mathsf S|+|\mathsf T|-\mathsf{pos}_{\mathsf S}(s)+ \sigma_{\mathsf S, \mathsf T} (\mathsf P, \mathsf Q)-\sigma_{\mathsf S\smallsetminus \{s\}, \mathsf T} (\mathsf P, \mathsf Q) \mod 2.$$ Indeed, listing the elements of the relevant sets in order, each quantity appearing above can be made explicit, and the verification is immediate. Switching the order of summation, we find $\mathsf Y^m$ can be rewritten as \begin{align*} (-1)^{|\mathsf S|+ |\mathsf T|} \sum_{s\in \mathsf S} (-1)^{\textsf{pos}_{\mathsf S}(s)} &\cdot \sum_{\substack{\mathsf P\subset \mathsf S\smallsetminus\{s\},\; \mathsf Q\subset \mathsf T\\|\mathsf P|=|\mathsf Q|}} (-1)^{\sigma_{\mathsf S\smallsetminus \{s\}, \mathsf T} (\mathsf P, \mathsf Q)} \cdot \mathsf B^m[\mathsf S\smallsetminus \mathsf P\smallsetminus \{s\}] \cdot {\mathsf B}^{m+g}[\mathsf T\smallsetminus \mathsf Q]\cdot \mathsf A[\mathsf P, \mathsf Q] \cdot \Phi_s \\&=(-1)^{|\mathsf S|+ |\mathsf T|}\cdot\sum_{s\in \mathsf S} (-1)^{\textsf{pos}_{\mathsf S}(s)} \cdot \mathsf X^m[\mathsf S \smallsetminus \{s\}, \mathsf T] \cdot \Phi_s,\end{align*} confirming \eqref{ym}. 

The derivation for $\mathsf Z^m$ is entirely similar, but more tedious. For the readers who wish to see the details, and may wonder how the determinant appears in \eqref{xmxm}, we give the argument below. The class $\widehat {\omega}$ in the expression \eqref{df} for $q^*\widetilde{\mathsf X}^m[\mathsf S, \mathsf T]$ arises in several ways: 
\begin{itemize} 
\item [(i)] First, we account for $\widehat {\omega}$ coming from $$q^*\widetilde {\mathsf A}[\mathsf P, \mathsf Q] = \det (a_{s+t-1} +\widehat {\omega} \cdot \Phi_{s+t-1})_{s\in \mathsf P, \,t\in \mathsf Q}.$$ The coefficient of $\widehat {\omega}$ is easily seen to be $$\sum_{s\in \mathsf P, t\in \mathsf Q} (-1)^{\textsf{pos}_{\mathsf P}(s)+ \textsf {pos}_{\mathsf Q}(t)} \cdot \Phi_{s+t-1}\cdot \mathsf A[\mathsf P\smallsetminus \{s\}, \mathsf Q\smallsetminus \{t\}].$$ Recalling \eqref{df}, we see that the contribution to $\mathsf Z^m$ is therefore 
\begin{align}\nonumber  \sum_{\substack{\mathsf P\subset \mathsf S,\,\, \mathsf Q\subset \mathsf T\\ |\mathsf P|=|\mathsf Q|}} (-1)^{\sigma_{\mathsf S, \mathsf T} (\mathsf P, \mathsf Q)} &\cdot {\mathsf B}^m[\mathsf S\smallsetminus \mathsf P] \cdot {\mathsf B}^{m+g} [\mathsf T\smallsetminus \mathsf Q] \cdot \sum_{s\in \mathsf P,\, t\in \mathsf Q} (-1)^{\textsf{pos}_{\mathsf P}(s)+ \textsf {pos}_{\mathsf Q}(t)} \cdot \Phi_{s+t-1}\cdot \mathsf A[\mathsf P\smallsetminus \{s\}, \mathsf Q\smallsetminus \{t\}]\\&=(-1)^{|\mathsf S|}\cdot \sum_{s\in \mathsf S, \,\,t\in \mathsf T} (-1)^{\mathsf {pos}_{\mathsf S}(s)+\mathsf {pos}_{\mathsf T} (t)} \cdot \mathsf X^m [\mathsf S\smallsetminus \{s\}, \mathsf T\smallsetminus \{t\}] \cdot \Phi_{s+t-1}\label{cont1}.
 \end{align} Here, we used the fact that for $s\in \mathsf P\subset \mathsf S$ and $t\in \mathsf Q\subset \mathsf T$, we have $$\sigma_{\mathsf S, \mathsf T}(\mathsf P, \mathsf Q) +{\mathsf {pos}_{\mathsf P}(s)+\mathsf {pos}_{\mathsf Q} (t)}\equiv \sigma_{\mathsf S\smallsetminus \{s\}, \mathsf T\smallsetminus \{t\}}(\mathsf P\smallsetminus \{s\}, \mathsf Q\smallsetminus \{t\}) +  {\mathsf {pos}_{\mathsf S}(s)+\mathsf {pos}_{\mathsf T} (t)}+|\mathsf S| \mod 2.$$
 \vskip.07in
 For the remaining part of the calculation, $\widehat {\omega}$ can only arise from 
\begin{equation}\label{rest} \sum_{
\substack{\mathsf P\subset \mathsf S,\,\, \mathsf Q\subset \mathsf T\\|\mathsf P|=|\mathsf Q|} }(-1)^{\sigma_{\mathsf S, \mathsf T} (\mathsf P, \mathsf Q)} \cdot q^*\widetilde{\mathsf B}^m[\mathsf S\smallsetminus \mathsf P] \cdot q^*\widetilde{\mathsf B}^{m+g} [\mathsf T\smallsetminus \mathsf Q] \cdot p^*{\mathsf A}[\mathsf P, \mathsf Q].\end{equation}

\item [(ii)] In \eqref{rest}, we account for matching $\widehat \delta^m$ and $\widehat \delta^{m+g}$ appearing in two terms $q^*\widetilde{b}_s^m$ and $q^*\widetilde{b}_t^{m+g}$ in $q^*\widetilde{\mathsf B}^m[\mathsf S\smallsetminus \mathsf P]$ and $q^*\widetilde{\mathsf B}^{m+g} [\mathsf T\smallsetminus \mathsf Q]$ respectively. Recalling equation \eqref{q33}, this yields the contribution 
\begin{align}\nonumber
\sum_{\substack{\mathsf P\subset \mathsf S,\,\, \mathsf Q\subset \mathsf T\\ |\mathsf P|=|\mathsf Q|}}\,\, \sum_{\substack{s\in \mathsf S\smallsetminus \mathsf P\\ t\in \mathsf T\smallsetminus \mathsf Q}} (-1)^{\sigma_{\mathsf S, \mathsf T} (\mathsf P, \mathsf Q)} &\cdot (-1)^{\nu+1} \cdot {\mathsf B}^m[\mathsf S\smallsetminus \mathsf P\smallsetminus \{s\}] \cdot {\mathsf B}^{m+g} [\mathsf T\smallsetminus \mathsf Q\smallsetminus \{t\}] \cdot \Phi_s\cdot \Phi_t \cdot \mathsf A[\mathsf P, \mathsf Q]\\&=-(-1)^{|\mathsf S|}\cdot \sum_{\substack{s\in \mathsf S,\,\,t\in \mathsf T}} (-1)^{\mathsf {pos}_{\mathsf S}(s)+\mathsf {pos}_{\mathsf T} (t)} \Phi_s\cdot \Phi_t \cdot \mathsf X^m[\mathsf S\smallsetminus \{s\}, \mathsf T\smallsetminus \{t\}].\label{cont3}
\end{align} Here, the sign $\nu$ is due to the graded tensor product: 
$$\nu = |\mathsf S\smallsetminus \mathsf P| - \mathsf {pos}_{\mathsf S\smallsetminus \mathsf P} (s) + \mathsf {pos}_{\mathsf T\smallsetminus \mathsf Q} (t),$$ and 
we used that $$\sigma_{\mathsf S, \mathsf T} (\mathsf P, \mathsf Q)\equiv \sigma_{\mathsf S\smallsetminus \{s\}, \mathsf T\smallsetminus \{t\}} (\mathsf P, \mathsf Q)+\mathsf {pos}_{\mathsf S}(s)+\mathsf {pos}_{\mathsf T} (t) +\nu +|\mathsf S|\mod 2.$$ 

\item [(iii)] Back to \eqref{rest}, the class $\widehat {\omega}$ could also arise from one of the $b$-terms in $q^*\widetilde{\mathsf B}^m[\mathsf S\smallsetminus \mathsf P]$. In light of equation \eqref{q33}, this amounts to selecting a term $q^*\widetilde{b}_s^m$ for $s\in \mathsf S\smallsetminus \mathsf P$ and replacing it by $p^*b_i^m\cdot z^{s-1-i}$, for some $1\leq i\leq s-1$, thus yielding 
\begin{align}\label{cont2a} \sum_{\substack{\mathsf P\subset \mathsf S,\,\, \mathsf Q\subset \mathsf T \\|\mathsf P|=|\mathsf Q|}}\, \sum_{s\in \mathsf S\smallsetminus \mathsf P}\, \sum_{i=1}^{s-1}& (-1)^{\sigma_{\mathsf S, \mathsf T} (\mathsf P, \mathsf Q)} \cdot {\mathsf B}^m[\mathsf S_{s\to i} \smallsetminus \mathsf P] \cdot z^{s-i-1} \cdot {\mathsf B}^{m+g} [\mathsf T\smallsetminus \mathsf Q] \cdot {\mathsf A}[\mathsf P, \mathsf Q].\end{align} We would like to compare \eqref{cont2a} with the following term appearing in \eqref{zm}:\begin{equation}\label{cont2bb}\sum_{s\in \mathsf S} \sum_{i=1}^{s-1} \mathsf X^m[\mathsf S_{s\to i}, \mathsf T]\cdot z^{s-1-i}.\end{equation} The latter equals
\begin{equation}\label{cont2b}\sum_{s\in \mathsf S} \sum_{i=1}^{s-1} \sum_{\substack{\mathsf P'\subset \mathsf S_{s\to i},\,\, \mathsf Q'\subset \mathsf T \\|\mathsf P'|=|\mathsf Q'|}} (-1)^{\sigma_{\mathsf S_{s\to i}, \mathsf T} (\mathsf P', \mathsf Q')} \cdot {\mathsf B}^m[\mathsf S_{s\to i} \smallsetminus \mathsf P'] \cdot z^{s-i-1} \cdot {\mathsf B}^{m+g} [\mathsf T\smallsetminus \mathsf Q'] \cdot {\mathsf A}[\mathsf P', \mathsf Q'].\end{equation} 
Each term in the sum \eqref{cont2a} also appears in \eqref{cont2b} for $\mathsf P'=\mathsf P,$ $\mathsf Q'=\mathsf Q$, but the converse is not true. The sum \eqref{cont2b} contains terms for which $\mathsf P'$ has the newly added $i$ in $\mathsf S_{s\to i}$ as a member; the residual set is denoted $\mathsf P^-\subset \mathsf S\smallsetminus \{s\}.$ Note that $$\mathsf A[\mathsf P', \mathsf Q'] = \sum_{t\in \mathsf Q'} (-1)^{\textsf{pos}_{\mathsf P'}(i)+\textsf{pos}_{\mathsf Q'}(t)} \cdot a_{i+t-1} \cdot \mathsf A[\mathsf P^-, \mathsf Q'\smallsetminus \{t\}].$$ Thus, writing $\mathsf Q^-=\mathsf Q'\smallsetminus \{t\}$, the additional terms in \eqref{cont2b} are 
\begin{align*} \sum_{\substack{s\in \mathsf S \\ t\in \mathsf T}}\, \sum_{i=1}^{s-1} \sum_{\substack{\mathsf P^-\subset \mathsf S\smallsetminus \{s\}\\ \mathsf Q^-\subset \mathsf T\smallsetminus \{t\}\\|\mathsf P^-|=|\mathsf Q^-|}} (-1)^{\tau}\cdot {\mathsf B}^m[\mathsf S\smallsetminus\{s\} \smallsetminus \mathsf P^-] \cdot {\mathsf B}^{m+g} [\mathsf T\smallsetminus \{t\}\smallsetminus \mathsf Q^-] \cdot {\mathsf A}[\mathsf P^-, \mathsf Q^-]\cdot a_{i+t-1} \cdot z^{s-i-1}\end{align*} where $$\tau=\sigma_{\mathsf S_{s\to i}, \mathsf T} (\mathsf P', \mathsf Q')+\textsf{pos}_{\mathsf P'}(i)+\textsf{pos}_{\mathsf Q'}(t)\equiv \sigma_{\mathsf S\smallsetminus \{s\}, \mathsf T\smallsetminus \{t\}}(\mathsf P^-, \mathsf Q^-)+\textsf{pos}_{\mathsf S}(s)+\textsf{pos}_{\mathsf T }(t)+|\mathsf S|\mod 2.$$ This congruence was already encountered in (i). The last sum simplifies to  
\begin{align}\label{cont2c}(-1)^{|\mathsf S|}\sum_{\substack {s\in \mathsf S,\, t\in \mathsf T}} (-1)^{\mathsf {pos}_{\mathsf S}(s)+\mathsf {pos}_{\mathsf T} (t)}  \cdot \mathsf X^m[\mathsf S\smallsetminus \{s\}, \mathsf T\smallsetminus \{t\}] \cdot \left(\sum_{i=1}^{s-1} a_{i+t-1} \cdot z^{s-i-1}\right).\end{align} In summary, the terms (iii) equal the difference \eqref{cont2bb} minus \eqref{cont2c}.

We have the similar contribution when $\widehat {\omega}$ is selected from $q^*\widetilde{b}_t^{m+g}$ in $q^*\widetilde{\mathsf B}^{m+g}[\mathsf T\smallsetminus \mathsf Q].$ 

 \end{itemize} 
Putting together contributions \eqref{cont1}, \eqref{cont3}, \eqref{cont2bb}, \eqref{cont2c}, we find the expression for $\mathsf Z^m$ in Lemma \ref{l7}. The term $\Psi_{s, t}$ arises as $$\Psi_{s, t}= \Phi_s \cdot \Phi_t - \Phi_{s+t-1} +\sum_{i=1}^{s-1} a_{i+t-1} z^{s-1-i}+ \sum_{j=1}^{t-1} a_{j+s-1} z^{t-1-j}.$$ Expanding out the $\Phi$'s via \eqref{phik}, the term $z^{s+t-2}$ cancels out, exhibiting $\Psi_{s, t}$ in the ideal generated by the $a$-classes. 
\qed

\begin{example}\label{exex}
\begin{itemize}
\item [(i)] Letting $\mathsf S_m=\mathsf T_m=\emptyset$ for all $m$, we find the vanishing of any $(d+1)$-fold product \begin{equation}\label{aprod} a_{k_1}\cdots a_{k_{d+1}}=0, \quad 1\leq k_1\leq \ldots \leq k_{d+1}\leq r.\end{equation} 
We can give a direct proof of this fact as follows. Once we choose distinct points $p_1, \dots, p_{d+1}\in C$, we may represent $a_{k_i}$ by a cycle supported on the closed subset of $\Quot_d$ for which $p_i$ lies in the support of the quotient sheaf. Then $a_{k_1}\cdots a_{k_{d+1}}$ vanishes because the locus of $\Quot_d$ whose quotient sheaf is nontrivial at each $p_1, \dots, p_{d+1}$ is empty. The complexity of the previous arguments is due to the presence of $b$-classes. 

\item [(ii)] The argument in (i) works in Chow groups. Here one has to use the additional fact that $p_k\in \mathsf {CH}_0(C)$ can be represented by differences of effective divisors $D_k-E_k,$ for $(d+1)$ pairs of divisors $(D_k, E_k)$ which are pairwise disjoint. 

\item [(iii)] Intersections of $a$-classes on Quot schemes of quotients of arbitrary rank are given by the Vafa-Intriligator formula \cite {B, I, ST, MO}. 
For zero dimensional quotients, this formula simplifies dramatically, as one can easily check: 
$$\int_{\quot_{d}} a_1^{n_1} \cdots a_r^{n_r}=\begin{cases} 1 & \text { if } n_1=\ldots=n_{r-1}=0, \,\,n_r=d\\ 0 & \text{ otherwise}.\end{cases}.$$ 
In fact, \eqref{aprod} implies the vanishing immediately.\footnote{The nonvanishing statement can be proven as follows. A surjective homomorphism $\lambda:V\twoheadrightarrow \cO_p$ induces the corresponding section $s_\lambda\in H^0(\Quot_d(V), \mathcal S^\vee_p)$ whose scheme-theoretic zero locus equals the smaller Quot scheme 
$$i:\Quot_{d-1}(V')\simeq \mathsf{Zero}(s_\lambda)\hookrightarrow \Quot_{d}(V),
$$
where $V':=\ker(\lambda)$ is the kernel bundle. Therefore, $a_r=c_r(\mathcal S^\vee_p)$ is represented by the pushforward of the fundamental class of the smaller Quot scheme. Iterating this observation together with the projection formula, we obtain $\int_{\Quot_d}a_r^d=1$.}

 \item [(iv)] Assign the following weights $$\textsf{wt }(a_k)=1, \quad \textsf{wt }(b_k^{m})=\frac{1}{2}, \quad \textsf{wt }(f_k)=0,$$ and extend the weights to any monomial by adding the weights of the variables. Fix a polynomial $\mathsf P$ in the variables $$a=(a_1, \ldots, a_r), \quad b=(b_k^m), \quad f=(f_2, \ldots, f_r)$$ which is homogeneous with respect to these weights. We have the following strengthening of (i): 
\end{itemize} 
\end{example}
\begin{corollary} \label{t2}
If $\mathsf P$ has weighted degree $>d$, then the vanishing $\mathsf P(a, b, f)=0$ holds in $\mathsf H^*(\quot_d, \mathbb Q).$
\end{corollary}
\proof We may assume that $\mathsf P$ is a monomial in the $a$ and $b$-classes. Consider the $b$-classes and define the sets $\mathsf S_m$ and $\mathsf T_m$ to record the indices $k$ for which $b_k^m$ and $b_k^{m+g}$ appear in $\mathsf P$ respectively. Similarly, the collection of indices $k$, with multiplicity, for which $a_k$ appears in $\mathsf P$ is denoted by $\mathsf K$. Clearly, the weight hypothesis implies $$|\mathsf K|+ \frac{1}{2}\sum_{m=1}^{g} \left(|\mathsf S_m|+|\mathsf T_m|\right)>d.$$ In particular either $$|\mathsf K|+\sum_{m=1}^{g}|\mathsf S_m|>d \text{ or } |\mathsf K|+\sum_{m=1}^{g} |\mathsf T_m|>d.$$ Assuming for instance the first case occurs, we find by Proposition \ref{ab} that $$\mathsf A[\mathsf K] \cdot \prod_{m=1}^{g} \mathsf X^m[\mathsf S_m, \emptyset]=0\implies \mathsf A[\mathsf K] \cdot \prod_{m=1}^{g} \mathsf B^m[\mathsf S_m]=0.$$ This is stronger than the vanishing of $\mathsf P$. \qedhere
\vskip.1in

\noindent We will not use the above corollary later. On the other hand, the next result is important for us. From now on, the subsets $\mathsf S$ of $\{1, 2, \ldots, r\}$ will be ordered increasingly. 

\begin{corollary}\label{cc} The vector space $\mathsf S^*(\quot_d)$ is spanned by the monomials \begin{equation}\label{mon}\mathsf A[\mathsf K] \cdot \prod_{m=1}^{2g} \mathsf B^m[\mathsf S_m]\end{equation} such that \begin{equation}\label{s}|\mathsf K|+\sum_{m=1}^{2g} |\mathsf S_m|\leq d.\end{equation} Here $\mathsf S_1, \cdots, \mathsf S_{2g}$ are subsets of distinct indices from $\{1, 2, \ldots, r\}$, while repetitions are allowed in the collection of indices $\mathsf K$. 
\end{corollary} 
\proof 
We can transform an arbitrary monomial in $a, b$-classes with at least $d+1$ terms into a combination of shorter monomials simply by successively applying Proposition \ref{ab}. Indeed, we note the leading term in $$\mathsf X^m[\mathsf S_m, \mathsf S_{m+g}] = \mathsf B^m[\mathsf S_m] \cdot \mathsf B^{g+m}[\mathsf S_{m+g}]+\ldots,$$ where the other terms contain strictly fewer $a$ and $b$-classes, see \eqref{xmxm}. Substituting, we obtain that $$\mathsf A[\mathsf K] \cdot \mathsf B^1[\mathsf S_1] \cdots \mathsf B^{2g}[\mathsf S_{2g}] $$ can be expressed as a sum of monomials with strictly fewer factors, unless \eqref{s} is satisfied. \qed

\begin{example} It can be shown that in $\mathsf {H}^*(\quot_d, \mathbb Q)$, for $1\leq t\leq d$ and $1\leq m_1,\dots, m_t\leq g$, we have the following relations: $$a_{k_1} \cdots a_{k_{d-t}} \cdot b_{p_1}^{m_1} b_{q_1}^{m_1+g} \cdots b_{p_t}^{m_t} b_{q_t}^{m_t+g} =  a_{k_1} \cdots a_{k_{d-t}} \left(\sum_{\sigma\in \textnormal{Stab}(\mathbf{m})} (-1)^\sigma a_{p_1+q_{\sigma(1)}-1}\cdots a_{p_t+q_{\sigma(t)}-1}\right).$$ 
Here $\textnormal{Stab}(\mathbf{m})$ consists of permutations $\sigma\in \mathfrak S_t$ such that $m_{\sigma(i)}=m_i,$ for all $1\leq i\leq t$. Since these relations will not be needed below, we leave the details to the interested reader. The proof is by induction on $t$, using Proposition \ref{ab}.\qed 
\end{example}

\subsection {Theorems \ref{t9} and \ref{t10}} 
We combine the results established above with Theorem 1, which will be proven in the next section. Theorems \ref{t9} and \ref{t10} follow immediately by routine bookkeeping. 
\vskip.1in

\noindent {\it Proof of Theorem \ref{t9}.} We have a surjection $$\mathbb Q[x_1, \ldots, x_r] / (x_1, \ldots, x_r)^{d+1}\to \mathsf R^*(\quot_d), \quad x_i \to a_i$$ which is well-defined by the vanishing \eqref{aprod}. Since monomials in $a$-classes of length at most $d$ are linearly independent by Theorem \ref{thm: monomial basis}, this morphism is furthermore injective. The generating series can be computed by counting the basis elements in degree $k$: $$\{x_1^{i_1} \cdots x_r^{i_r}: \quad 2(i_1+2i_2+\cdots + ri_r)=k, \quad i_1+\ldots+i_r\leq d\}.$$ We have \makeatletter
\begingroup
\tagsleft@false
\begin{align*}\sum_{d, k} q^d t^k \dim_{\mathbb Q} \mathsf R^{k}(\quot_d)= \sum_{i_1+\ldots+i_r\leq d} q^d t^{2(i_1+2i_2+\cdots + r i_r)} = \frac{1}{(1-q)(1-qt^2) \cdots (1-qt^{2r})}. \tag*{\(\square\)}\end{align*}
\endgroup
\makeatother

\vskip.1in
Fixing a point $p\in C$, we can define the classes $a_k$ in the Chow ring of $\quotd$ via the restriction of $\mathcal S^\vee$ to $\quot_{d}\times \{p\}$. The arguments above also make sense in Chow, yielding isomorphic answers; Example \ref{exex} (ii) provides the necessary modifications. 
\begin{corollary} The cycle map is injective on the subring of the Chow ring of $\quotd$ generated by $a$-classes. 
\end{corollary} 

The proof of Theorem \ref{t10} is entirely similar to the argument given for Theorem \ref{t9} above. This time, we count the monomials \eqref{mon} in Corollary \ref{cc}. These monomials form a basis for $\mathsf S^*(\Quot_d)$ by Theorem \ref{thm: monomial basis}. 
\qed

\vskip.3in

\section{The monomial basis}\label{sec: monomial basis}

In this section, we prove Theorem \ref{thm: monomial basis} regarding the monomial basis for $\mathsf H^*(\quot_d)$ and Theorem \ref{thm: perverse filtration} concerning the perverse filtration. The arguments use the results of \cite {JL} which describe the cohomology $\mathsf{H}^*(\Quot_d,\BQ)$ in terms of the shuffle product. 

\subsection{The shuffle product}\label{sec: The shuffle product}

We first recall several results in \cite{JL} that are relevant to our applications. Let $\Coh_d$ be the moduli stack of zero-dimensional sheaves of length $d$ on $C$ with its cohomology ring denoted by $$\BH_d=\mathsf H^*(\Coh_d,\BQ).$$ When $d=1$, we have $\Coh_1\simeq C\times B\mathbb{G}_m$. We write
$$e^\alpha_k:=\alpha\cdot z^k\in \mathsf H^*(C,\BQ)[z]\simeq \mathsf H^*(\Coh_1,\BQ)=\BH_1.
$$
For general $d\geq 0$, there exists a natural isomorphism \cite[Equation (15)]{JL}
\begin{equation}\label{eq:isom}
\BH_d\simeq \Big(\mathsf H^*(C,\BQ)^{\otimes d}[z_1,\dots, z_d]\Big)^{\mathfrak{S}_d}=:\Sym_d(\mathsf H^*(C,\BQ)[z]),
\end{equation}
where the symmetric group $\mathfrak{S}_d$ permutes both cohomology classes and $z$-variables following the Koszul sign rule. Under this isomorphism, \cite[Theorem B]{JL} shows that the cohomological Hall algebra product is equal to the shuffle algebra product $\star$ defined as follows. Given $f\in \Sym_d(\mathsf H^*(C,\BQ)[z])$ and $g\in \Sym_e(\mathsf H^*(C,\BQ)[z])$, their shuffle product is given by
\[
f\star g
=\sum_{\sigma\in \mathrm{Sh}_{d,e}}\sigma\left(f(z_1,\dots, z_d)\cdot g(z_{d+1},\dots, z_{d+e})\cdot\hspace{-10pt}
\prod_{\substack{1\leq i\leq d\\d+1\leq j\leq d+e}}\hspace{-5pt}\left(1+\frac{\Delta_{ij}}{z_j-z_i}\right)\right).
\]
Here, $\mathrm{Sh}_{d,e}$ consists of permutations $\sigma\in S_{d+e}$ such that $$\sigma(1)<\cdots<\sigma(d), \quad \sigma(d+1)<\cdots<\sigma(d+e),$$ and $\Delta_{ij}\in \mathsf H^*(C\times \cdots \times C)$ denotes the diagonal class on the $(i,j)$ factors.

The shuffle product is related to the cohomology $\mathsf H^*(\Quot_d,\BQ)$ as follows. The universal quotient sheaf $\CQ$ on $\Quot_d\times C$ gives a morphism $\Quot_d\rightarrow \Coh_d$ which in turn induces a surjective pullback homomorphism $$\BH_d\twoheadrightarrow \mathsf H^*(\Quot_d,\BQ).$$ By \cite[Theorem D]{JL}, its kernel is characterized by the shuffle product 
\begin{equation}\label{eq: Quot tautological relations}
I_d:=\ker\left(\BH_d\twoheadrightarrow \mathsf H^*(\Quot_d,\BQ)\right)=\sum_{\substack{d_1\geq 0,\ d_2>0\\d_1+d_2=d}} \BH_{d_1}\star\, (e(V^{[d_2]})\cup \BH_{d_2}).
\end{equation}
Here, $V^{[d_2]}$ denotes the tautological bundle on $\Coh_{d_2}$ whose fiber at $Q\in \Coh_{d_2}$ is a $(rd_2)$-dimensional vector space $\Hom(V,Q)$. 

There are two difficulties in using the above formula to study $\mathsf H^*(\Quot_d,\BQ)$. The first is due to the terms involving the diagonal classes in the shuffle product. The second is due to the lower order term in 
$$e(V^{[1]})=z^r-v\cdot \omega\cdot z^{r-1}\in \mathsf H^*(C)[z]=\BH_1,$$
where $v=\deg(V)$. To address both of these complications, we use the ``$z$-degree filtration" 
$$0=F_{-1}\BH_d\subseteq F_0\BH_d\subseteq F_1\BH_d\subseteq \cdots \subseteq \BH_d
$$
where $F_k\BH_d$ is spanned by $f\in \big(\mathsf H^*(C,\BQ)^{\otimes d}[z_1,\dots, z_d]\big)^{\mathfrak{S}_d}$ of total $z$-degree at most $k$. The filtration $F_\bullet\mathsf H^*(\Quot_d,\BQ)$ is simply defined as the image of $F_\bullet \BH_d$ under the surjection $$\BH_d\twoheadrightarrow \mathsf H^*(\Quot_d,\BQ).$$ Note that the $F$-filtration is multiplicative with respect to the cup product by definition. In \cite[Proposition 3.10, 3.11]{JL}, it is also proven that the $F$-filtration is multiplicative with respect to the shuffle product, i.e., 
\[
\star:F_k\BH_d\otimes F_\ell \BH_e\rightarrow F_{k+\ell}\BH_{d+e}.
\]
Furthermore, the associated graded product is equal to the shuffle product with trivial kernel, i.e., 
\[
\overline{f}\star^{\gr}\overline{g}=\overline{
\sum_{\sigma\in \mathrm{Sh}_{d,e}}\sigma\left(f(z_1,\dots, z_d)\cdot g(z_{d+1},\dots, z_{d+e})\right).
}
\]
In the above, we wrote $\overline{f}\in \gr^F_k\BH_d=F_{k}\BH_d/F_{k-1}\BH_d$ for the associated graded element corresponding to $f\in F_k \BH_d$. Note that $\overline{e(V^{[1]})}=z^r$ no longer has lower order terms. 

\begin{proposition}\label{prop: associated graded}
    There exists a natural ring isomorphism
    \begin{equation}\label{eq: main conclusion}
        \gr^F_\bullet \mathsf H^*(\Quot_d,\BQ)\simeq \Sym_d(\mathsf H^*(C,\BQ)[z]/z^r),
    \end{equation}
    where the left hand side is equipped with the associated graded cup product. Furthermore, we have
    \begin{equation}\label{eq:series}
\sum_{d=0}^{\infty} \sum_k \sum_i q^d t^k u^i \dim_{\mathbb Q} \gr^F_{i}{\mathsf H}^k (\quot_d, \mathbb Q) = \prod_{j=0}^{r-1}\frac{(1+qt^{2j+1}u^{j})^{2g}}{(1-qt^{2j}u^{j})(1-qt^{2j+2}u^{j})}.
\end{equation}
\end{proposition}

\begin{proof}

Since the filtration $F_{\bullet}$ admits a natural splitting, we have a vector space identification
$$\gr^F_\bullet \Sym_d(\mathsf H^*(C,\BQ)[z])=\Sym_d(\mathsf H^*(C,\BQ)[z]).
$$
Define the kernel ideal
$$J_d:=\ker\Big(\Sym_d(\mathsf H^*(C,\BQ)[z])\twoheadrightarrow \Sym_d(\mathsf H^*(C,\BQ)[z]/z^r)\Big). 
$$
By definition of $\Sym_d(-)$, the kernel $J_d$ is spanned by elements of the form 
$$x_1\star^{\gr} \cdots \star^{\gr} x_d
$$
for $x_1,\dots, x_{d-1}\in \mathsf H^*(C,\BQ)[z]$ and $x_d\in z^r\cdot \mathsf H^*(C,\BQ)[z]$. Recall that $\star^{\gr}$ is the standard shuffle product with trivial kernel. Consider the diagram 
\begin{center}
\begin{tikzcd}
0 \arrow[r] & \gr^F_\bullet I_d \arrow[r] & {\gr^F_\bullet \Sym_d(\mathsf H^*(C,\BQ)[z])} \arrow[r]                  & {\gr^F_\bullet \mathsf H^*(\Quot_d,\BQ)} \arrow[r] & 0 \\
0 \arrow[r] & J_d \arrow[r]               & {\Sym_d(\mathsf H^*(C,\BQ)[z])} \arrow[r] \arrow[u, equal] & {\Sym_d(\mathsf H^*(C,\BQ)[z]/z^r)} \arrow[r]      & 0,
\end{tikzcd}
\end{center}
where the equality in the middle is the identification above. Since $z^r=\overline{e(V^{[1]})}$ as noted earlier, the composition morphism $J_d\rightarrow \gr^F_\bullet \mathsf H^*(\Quot_d,\BQ)$ vanishes by \eqref{eq: Quot tautological relations}. Therefore, we obtain a surjective ring homomorphism 
$$\Sym_d(\mathsf H^*(C,\BQ)[z]/z^r)\twoheadrightarrow \gr^F_\bullet \mathsf H^*(\Quot_d,\BQ).
$$ Since both sides have the same dimension, as explained below, this must be an isomorphism. 

The equality of dimensions is well-known. For the left hand side, we have $$\Sym_d(\mathsf H^*(C,\BQ)[z]/z^r)= \Sym_d \left(\oplus_{k=0}^{r-1}\mathsf H^*(C, \BQ)[-2k]\right),$$ while for the right hand side the dimension is encoded by the series \eqref{poly}: $$\prod_{k=0}^{r-1} \frac{(1+qt^{2k+1})^{2g}}{(1-qt^{2k})(1-qt^{2k+2})}.$$ Each term in the product corresponds to a summand on the left hand side. 

Once the isomorphism \eqref{eq: main conclusion} is established, the generating series \eqref{eq:series} is a refinement of \eqref{poly} that additionally keeps track of the graded pieces. A quick argument uses the plethystic exponential formula of $\mathsf H^*(C,\BQ)[z]/z^r$. \end{proof}

\subsection{The Atiyah--Bott generators via shuffle product}

Fix an ordered basis of $\mathsf H^*(C,\BQ)$
\begin{equation}\label{eq: ordered basis}
    1<\delta^1<\cdots <\delta^{2g}<\omega,
\end{equation}
where $\delta^m$ is defined in \eqref{eq: dual basis}. In what follows, we compute the images of the Atiyah--Bott classes in the associated graded with respect to the degree filtration.

\begin{lemma}\label{lem: comparison}
    The $k$-th Atiyah--Bott classes satisfy 
    $$f_k,\ b_k^m,\ a_k\in F_{k-1} \mathsf H^*(\Quot_d).$$
    In the associated graded $\gr^F_{k-1} \mathsf H^*(\Quot_d,\BQ)$, they are given by the formulas
    \begin{align*}
    \overline{f_k}&=\tfrac{1}{(d-1)!}\cdot\overline{e^1_0\star\cdots\star e^1_0\star e^1_{k-1}},\quad k=2,\dots,r,\\
    \overline{b_k^m}&=\tfrac{1}{(d-1)!}\cdot\overline{e^1_0\star\cdots\star e^1_0\star e^{\delta^m}_{k-1}},\quad k=1,\dots,r,\ m=1,\dots, 2g,\\
    \overline{a_k}&=\tfrac{1}{(d-1)!}\cdot\overline{e^1_0\star\cdots\star e^1_0\star e^\omega_{k-1}},\quad k=1,\dots, r.
    \end{align*}
\end{lemma}

\proof Let $p:\Quot_d\times C_\bullet\to \Quot_d$ and $q:\Quot_d\times C_\bullet\to C_\bullet$ be the two projections. Here, $C_\bullet$ is just a copy of the curve $C$ and we use the subscript to distinguish it from other factors of $C$ which will appear later. The Atiyah--Bott classes, originally defined as the K\"unneth components, can be equivalently expressed in terms of the dual basis and push-pull operations, i.e., 
\[
a_k=p_*(c_k(\CS^\vee)\cdot q^* \omega),\quad b_k^m=p_*(c_k(\CS^\vee)\cdot q^*\delta^m),\quad f_k:=p_*(c_k(\CS^\vee)\cdot q^* 1).
\]
Furthermore, the universal exact sequence $$0\to \CS\to q^*V\to \CQ\to 0$$ allows us to rewrite these as 
\[
a_k=\left[ p_*\left(\frac{c(q^*V^\vee)}{c(\CQ^\vee)}
\cdot q^*\omega\right)\right]_{2k},\ \
b_k^m=\left[ p_*\left(\frac{c(q^*V^\vee)}{c(\CQ^\vee)}
\cdot q^*\delta^m\right)\right]_{2k-1},\ \
f_k=\left[ p_*\left(\frac{c(q^*V^\vee)}{c(\CQ^\vee)}
\cdot q^*1\right)\right]_{2k-2}.
\] Here, we write $(-)^\vee$ for the $K$-theoretic dual.
The multi-degree Atiyah--Bott classes, denoted by $a$, $b$, and $f$, are defined as the terms inside the square brackets, before picking out the specified cohomological degrees. For instance, $$a=\sum_{k=0}^{r} a_k=p_*\left(\frac{c(q^*V^\vee)}{c(\CQ^\vee)}
\cdot q^*\omega\right).$$ Since the universal quotient sheaf $\CQ$ is pulled back from $\Coh_d\times C$, the above formulas provide a natural lift of the Atiyah--Bott classes 
$$a_k,\ b_k^m,\ f_k\in \BH_d=\mathsf H^*(\Coh_d,\BQ),$$
for which we use the same notation. We prove the lemma for these lifted Atiyah--Bott classes, which implies the same for the original classes before lifting. 

The isomorphism $\BH_d\simeq \Sym_d(\mathsf H^*(C,\BQ)[z])$ of equation \eqref{eq:isom} is defined using the moduli stack of full flags of the zero-dimensional sheaves of length $d$. Under this isomorphism, we have
$$c(\CQ^\vee)=\prod_{i=1}^d c((\CO_{\Delta_{i\bullet}}(z_i))^\vee)=\prod_{i=1}^d c(\CO(-z_i)-\CO(\Delta_{i\bullet}-z_i))=\prod_{i=1}^d \left(\frac{1-z_i}{1-z_i+\Delta_{i\bullet}}\right).
$$
This holds in a completion (with respect to the cohomological degree) of
$$\Sym_d(\mathsf H^*(C,\BQ)[z])\otimes \mathsf H^*(C,\BQ)\subseteq \mathsf H^*(C_1\times \cdots\times C_d\times C_\bullet)[z_1,\dots, z_d].$$ Here, the subscripts in $C_1\times \cdots \times C_d\times C_\bullet$ are again used to distinguish different factors of the same curve and $\Delta_{i\bullet}$ is the diagonal class pulled back from $C_i\times C_\bullet$. 

Using the above observations, we can compute the multi-degree $f$-class as 
\begin{align*}
    f
    &=\int_{C_\bullet} (1-v\cdot \omega_\bullet)\prod_{i=1}^d \left(1+\frac{\Delta_{i\bullet}}{1-z_i}\right)\\
    &=\sum_{\emptyset\subseteq I\subseteq [d]}
    \int_{C_\bullet}(1-v\cdot \omega_\bullet)\cdot \Delta_{I\bullet}\cdot \prod_{i\in I}\frac{1}{1-z_i}\\
    &=\left(\sum_{\emptyset\subsetneq I\subseteq [d]}\Delta_{I}\cdot\prod_{i\in I}\frac{1}{1-z_i}\right)-v\cdot\sum_{\emptyset\subseteq I\subseteq [d]}\Delta_{I,*}(\omega)\cdot\prod_{i\in I}\frac{1}{1-z_i}.
\end{align*}
Let us explain the notation. The integral $\int_{C_\bullet}$ simply means the pushforward $p_*$, and $v=\deg(V)$. The subscripts $(-)_i$ or $(-)_\bullet$ denote the cohomology classes pulled back from $C_i$ or $C_\bullet$, respectively. For a subset $ I\subseteq [d]=\{1,\dots, d\}$, we write $$\Delta_I\in \mathsf H^{2|I|-2}\left(\prod_{i\in I}C_i\right), \quad \Delta_{I\bullet}\in \mathsf H^{2|I|}\left(\left(\prod_{i\in I}C_i\right)\times C_\bullet\right)$$ for the small diagonal classes. Lastly, $\Delta_{I,*}(\alpha)$ denotes $\Delta_I\cdot \alpha_i$ for any choice of $i\in I$. If $I=\emptyset$, we set $\Delta_{\emptyset,*}(\omega)=1$. 

Similarly, the multi-degree $b$-class is given by 
\begin{align*}
    b^m&=\sum_{\emptyset\subseteq I\subseteq [d]}\int_{C_\bullet}(1-v\cdot \omega_\bullet)\cdot \Delta_{I\bullet}\cdot \prod_{i\in I}\frac{1}{1-z_i}\cdot (\delta^m)_\bullet\\
    &=\sum_{\emptyset\subsetneq I\subseteq [d]}\Delta_{I,*}(\delta^m)\cdot \prod_{i\in I}\frac{1}{1-z_i},
\end{align*}
and the multi-degree $a$-class is given by
\begin{align*}
    a&=\sum_{\emptyset\subseteq I\subseteq [d]}\int_{C_\bullet}(1-v\cdot \omega_\bullet)\cdot \Delta_{I\bullet}\cdot \prod_{i\in I}\frac{1}{1-z_i}\cdot \omega_\bullet\\
    &=\sum_{\emptyset\subseteq I\subseteq [d]}\Delta_{I,*}(\omega)\cdot \prod_{i\in I}\frac{1}{1-z_i}.
\end{align*}

The usual Atiyah--Bott classes can be recovered by taking the appropriate degrees according to $$|f_k|=2k-2,\quad |b_k^m|=2k-1,\quad |a_k|=2k.$$ 
We start with the $a$-classes. For $k=1,\dots, r$, we have 
\begin{align*}
    a_k
    &=\left[\sum_{\emptyset\subseteq I\subseteq [d]}\Delta_{I,*}(\omega)\cdot \prod_{i\in I}\frac{1}{1-z_i}\right]_{2k}\\
    &=\sum_{\emptyset \subsetneq I\subseteq [d]}\Delta_{I,*}(\omega)\cdot\left[\prod_{i\in I}\frac{1}{1-z_i}\right]_{2(k-|I|)}
\end{align*}
which clearly lies inside $F_{k-1}$. Since every summand with $|I|\geq 2$ lies in $F_{k-2}$, the associated graded element is given by
$$\overline{a_k}
    =\overline{\sum_{1\leq i\leq d}\omega_i z_i^{k-1}}=\tfrac{1}{(d-1)!}\cdot\overline{e^1_0\star\cdots\star e^1_0\star e^\omega_{k-1}}.$$
For the second equality, we used the fact that $F_\bullet$ is multiplicative with respect to the Hall product and the associated graded Hall product is the shuffle product with trivial kernel \cite[Theorem C]{JL}. 

Now we consider the $b$-classes. For $k=1,\dots, r$, $m=1,\dots, 2g$ we have
\begin{align*}
    b_k^m
    &=\left[\sum_{\emptyset\subsetneq I\subseteq [d]}\Delta_{I,*}(\delta^m)\cdot \prod_{i\in I}\frac{1}{1-z_i}\right]_{2k-1}\\
    &=\sum_{\emptyset\subsetneq I\subseteq [d]}\Delta_{I,*}(\delta^m)\cdot \left[\prod_{i\in I}\frac{1}{1-z_i}\right]_{2(k-|I|)}
\end{align*}
which clearly lies inside $F_{k-1}$. For the same reason, we have
$$\overline{b_k^m}=\overline{\sum_{1\leq i\leq d} (\delta^m)_iz_i^{k-1}}=\tfrac{1}{(d-1)!}\cdot\overline{e^1_0\star\cdots\star e^1_0\star e^{\delta^m}_{k-1}}.
$$

Lastly, for $k=2,\dots,r$, we have
\begin{align*}
    f_k
    &=\left[\left(\sum_{\emptyset\subsetneq I\subseteq [d]}\Delta_{I}\cdot\prod_{i\in I}\frac{1}{1-z_i}\right)-v\cdot\sum_{\emptyset\subseteq I\subseteq [d]}\Delta_{I,*}(\omega)\cdot\prod_{i\in I}\frac{1}{1-z_i}
    \right]_{2k-2}\\
    &=\sum_{\emptyset\subsetneq I\subseteq [d]}\Delta_{I}\cdot\left[\prod_{i\in I}\frac{1}{1-z_i}\right]_{2(k-|I|)}-v\cdot\sum_{\emptyset\subseteq I\subseteq [d]}\Delta_{I,*}(\omega)\left[\prod_{i\in I}\frac{1}{1-z_i}\right]_{2(k-|I|-1)}
\end{align*}
which clearly lies inside $F_{k-1}$. Similarly, the associated graded is given by 
\makeatletter
\begingroup
\tagsleft@false
\begin{align*}\overline{f_k}=\overline{\sum_{1\leq i\leq d} z_i^{k-1}}=\tfrac{1}{(d-1)!}\cdot\overline{e^1_0\star\cdots\star e^1_0\star e^{1}_{k-1}},\quad k\geq 2.\tag*{\(\square\)}\end{align*}
\endgroup
\makeatother

\subsection{Proof of the monomial basis}

We prove a general algebraic statement first. Let $A$ be a finite dimensional unital $\BZ_{\geq 0}$-graded commutative $\BQ$-algebra such that $A_{(0)}=\BQ\cdot 1$. We denote its ring multiplication by $\cup$ by analogy with the cup product in cohomology. Fix an ordered homogeneous basis $$1=v_1<v_2<v_3<\cdots$$ 
of $A$. The ring structure of $A$ endows $\Sym_d(A):=(A^{\otimes d})^{\mathfrak{S}_d}$ with a product structure also denoted by $\cup$. Given $x_1,\dots, x_d\in A$, we write
$$x_1\star\cdots\star x_d:=\sum_{\sigma\in \mathfrak{S}_d}\sigma(x_1\otimes \cdots\otimes x_d)\in \Sym_d(A).
$$
For each nonunital basis element $x$, we define the following element in $\Sym_d(A):$ 
$$p(x):=\frac{1}{(d-1)!}\,1\star\cdots\star 1\star x=(x\otimes 1\otimes \cdots \otimes 1)+(1\otimes x\otimes\cdots\otimes 1)+\cdots +(1\otimes 1\otimes \cdots \otimes x).
$$
This notation is motivated by the power sum symmetric polynomials. 

\begin{lemma}\label{lem: abstract basis}
In the above setting, $\Sym_d(A)$ admits a basis given by elements of the form
$$p(x_1)\cup\cdots\cup p(x_k)
$$
where $0\leq k\leq d$ and $x_1,\dots, x_k$ are nonunital basis elements such that $x_1\leq \cdots \leq x_k$ with strict inequalities for odd degree adjacent elements. 
    
\end{lemma}

\begin{proof}
In order to prove this, we introduce the length filtration 
$$0=G_{-1}\subseteq G_0\subseteq\cdots \subseteq G_d=\Sym_d(A),
$$
where $G_k$ is spanned by $x_1\star \cdots \star x_d$ with at most $k$ nonunital elements in $x_1,\dots, x_d$. This is clearly multiplicative with respect to $\cup$, so we have 
$$p(x_1)\cup\cdots\cup p(x_k)\in G_k. 
$$
In fact, we claim that
$$p(x_1)\cup\cdots\cup p(x_k)\in\left(\frac{1}{(d-k)!}\,\underbrace{1\star\cdots \star 1}_{d-k}\,\star x_1\,\star\cdots\star x_k\right)+G_{k-1}.$$
The left hand side is 
$$\left(\sum_{i=1}^d x_1^{(i)}\right)\cup\cdots\cup \left(\sum_{i=1}^d x_k^{(i)}\right).
$$ (The notation $x_\ell^{(j)}$ means that $x_\ell$ is placed in position $j$ in the tensor product.) 
If we expand this product and work modulo $G_{k-1}$, this becomes a summation of 
$$\pm 1\otimes\cdots \otimes 1\otimes x_{\sigma(1)}\otimes 1\otimes \cdots \otimes 1\otimes x_{\sigma(k)}\otimes 1\otimes \cdots \otimes 1
$$
indexed by a choice of a subset $I\subseteq [d]$ of size $k$ and $\sigma\in S_k$. The sign $\pm$ depends only on the parity of $x$ classes and $\sigma$. This clearly matches with the other side, hence proving the claim. 

By the above argument, it suffices to establish the following statement: $\Sym_d(A)$ admits a basis given by the elements of the form 
$$\frac{1}{(d-k)!}1\star\cdots \star 1\star x_1\star\cdots\star x_k
$$
where $0\leq k\leq d$ and $x_1,\dots, x_k$ are nonunital basis elements such that $x_1\leq \cdots \leq x_k$ with strict inequalities for odd degree adjacent elements. This follows from the fact that the shuffle product with trivial kernel coincides with the standard symmetric algebra, see for example \cite[Lemma 3.1]{JL}.\end{proof}

\begin{proof}[Proof of Theorem \ref{thm: monomial basis}]

It suffices to show that the monomials in $a$, $b$, and $f$-classes of length at most $d$ form a basis of $\gr^F_\bullet \mathsf H^*(\Quot_d,\BQ)$ after taking the associated graded. Recall from \eqref{eq: main conclusion} that we have an isomorphism of rings 
\[
\gr^F_\bullet \mathsf H^*(\Quot_d,\BQ)\simeq \Sym_d(\mathsf H^*(C,\BQ)[z]/z^r).
\]
Lemma \ref{lem: comparison} expresses the images of the Atiyah--Bott classes in terms of the power sums 
\begin{align*}
    \overline{f_k}&=p(z^{k-1}),\quad\hspace{21pt} k=2,\dots,r,\\
    \overline{b_k^m}&=p(\delta^m\cdot z^{k-1}),\quad k=1,\dots,r,\ m=1,\dots, 2g,\\
    \overline{a_k}&=p(\omega\cdot z^{k-1}),\quad\hspace{6pt} k=1,\dots, r.
    \end{align*}
We apply Lemma \ref{lem: abstract basis} to the ring $A=\mathsf H^*(C)[z]/z^r$ with the ordered basis
$$1<\delta^1<\cdots<\delta^{2g}<\omega<z^1<\delta^1z^1<\cdots<\delta^{2g}z^1<\omega z^1<z^2<\cdots<\omega z^{r-1}. 
$$
This completes the proof.\end{proof}

We finish this subsection by comparing the filtration $F_\bullet \BH_d$ with the so-called Chern filtration. 

\begin{definition}\label{def: Chern filtration}
    The Chern filtration $C_\bullet \BH_d$ is the smallest multiplicative filtration such that 
\[
p_*\big(\ch_{k+1}(\CQ)\cdot q^*\gamma\big)\in C_{k}\mathsf H^*(\Coh_d,\BQ),\quad k\geq 0,\ \gamma\in \mathsf H^*(C,\BQ),
\]
where $\CQ$ is the universal sheaf on $\Coh_d\times C$ and $p, q$ are the two projections from $\Coh_d\times C$. The Chern filtration $C_\bullet \mathsf H^*(\Quot_d,\BQ)$ is defined as the image filtration under $\BH_d\twoheadrightarrow \mathsf H^*(\Quot_d,\BQ)$. 
\end{definition}

\begin{remark}\label{rmk: equivalent definitions}
    One can equivalently define $C_\bullet \BH_d$ as the smallest multiplicative filtration such that 
\[
p_*\big(c_{k+1}(-\CQ^\vee)\cdot q^*\gamma\big)\in C_{k}\mathsf H^*(\Coh_d,\BQ),\quad k\geq 0,\ \gamma\in \mathsf H^*(C,\BQ).
\]
Equivalence between the two definitions follows easily from Newton's identities relating the Chern characters to Chern classes. In the process, a standard diagonal trick, stated explicitly in \cite[Proposition 4.2]{S}, is also necessary. The $K$-theoretic identity $\CS^\vee=q^*V^\vee-\CQ^\vee$ on $\Quot_d\times C$ implies that $C_\bullet \mathsf H^*(\Quot_d,\BQ)$ can also be defined using the $a, b, f$-classes as in \eqref{eq: Chern filrtaion using abf.}.

\end{remark}

\begin{corollary}\label{cor:coincide}
    We have an equality of the filtrations $C_\bullet \BH_d=F_\bullet \BH_d$. In particular, we have 
    \[C_\bullet \mathsf H^*(\Quot_d,\BQ)=F_\bullet \mathsf H^*(\Quot_d,\BQ).\] 
\end{corollary}

\begin{proof}
    We write $c_k(\gamma):=p_*\big(c_{k+1}(-\CQ^\vee)\cdot q^*\gamma\big)$. By the proof of Lemma \ref{lem: comparison}, we have 
    \begin{equation}\label{eq: ckgamma}
        c_k(\gamma)\in \sum_{i=1}^d \gamma_iz_i^k + F_{k-1}\BH_d\subseteq F_k \BH_d. 
    \end{equation}
    This implies $C_\bullet\BH_d\subseteq F_\bullet\BH_d$. 

    We prove the other inclusion $F_n\BH_d\subseteq C_n\BH_d$ by induction on $n$. Note that this is trivial if $n=-1$, so we let $n\geq 0$. Let $x\in F_n\BH_d$ be any element. By a simple modification of the proof of Lemma \ref{lem: abstract basis}, $x$ can be written as a linear combination of elements of the form 
    \[
    p(\gamma_1 z^{k_1})\cup \cdots \cup p(\gamma_\ell z^{k_\ell})\quad\textnormal{such that}\quad \sum_{i=1}^\ell k_i\leq n,
    \]
    where $\gamma_iz^{k_i}\in \mathsf H^*(C,\BQ)[z]$ is a homogeneous nonunital element. We allow $\ell=0$, in which case the empty cup product is interpreted as the unit element. Therefore, we conclude
    \begin{align*}
        p(\gamma_1 z^{k_1})\cup \cdots \cup p(\gamma_\ell z^{k_\ell})
        &\in c_{k_1}(\gamma_1)\cdots c_{k_\ell}(\gamma_\ell)+F_{n-1}\BH_d\\
        &\subseteq C_n\BH_d + F_{n-1}\BH_d\\
        &\subseteq C_n\BH_d. 
    \end{align*}
    Here, we used \eqref{eq: ckgamma} for the first line, $\sum_{i=1}^\ell k_i\leq n$ for the second line, and the induction hypothesis $F_{n-1}\BH_d\subseteq C_{n-1}\BH_d$ for the last line. This completes the proof. \end{proof}

\subsection{An example} \label{sec: comparing basis} 
    There are at least three bases of $\mathsf H^*(\Quot_d,\BQ)$, namely, the monomial basis from Theorem \ref{thm: monomial basis}, the shuffle basis \cite[Theorem D]{JL}, and the Nakajima-type basis  \cite[Theorem 1]{MN}. As we explain below, they are mutually distinct even after possible rescaling and reordering. We illustrate this in the case of $ \mathsf H^4(\Quot_2(\CO_{\mathbb{P}^1}^{\oplus 3}),\BQ)$. Note that we have
    $$\BH_2^4\simeq \mathsf H^4(\Quot_2(\CO_{\mathbb{P}^1}^{\oplus 3}),\BQ),$$ 
    since relations in \eqref{eq: Quot tautological relations} start from cohomological degree $6$ for $\Quot_2$. 
    
    Clearly, the monomial basis of this cohomology group consists of 
    \[
    a_2,\quad a_1^2,\quad a_1f_2,\quad f_2^2,\quad f_3. 
    \]
    Following the proof of Lemma \ref{lem: comparison}, we have
    \[
    a_1=\omega_1+\omega_2,\quad a_2=\omega_1z_1+\omega_2z_2+\omega_1\omega_2,\quad f_2=z_1+z_2+\omega_1+\omega_2,\quad f_3=z_1^2+z_2^2+(\omega_1+\omega_2)(z_1+z_2). 
    \]
    On the other hand, the shuffle basis of $\mathsf H^4(\Quot_2(\CO_{\mathbb{P}^1}^{\oplus 3}),\BQ)$ consists of
    \begin{align*}
        e_0^\omega\star e_0^\omega&=2\omega_1\omega_2=a_1^2,\\
        e_0^1\star e_1^\omega &= \omega_1z_1+\omega_2z_2+\omega_1\omega_2 = a_2,\\
        e_0^\omega \star e_1^1&=\omega_1z_2+\omega_2z_1+\omega_1\omega_2=a_1f_2-a_2,\\
        e_1^1\star e_1^1&=2z_1z_2=f_2^2-a_1f_2-f_3, \\
        e_0^1\star e_2^1&=z_1^2+z_2^2+(\omega_1+\omega_2)(z_1+z_2)=f_3.
    \end{align*}
    This is clearly distinct from the monomial basis. 

    Before comparing the above basis to the Nakajima-type basis of \cite{MN}, we explain how to compute the $A$-operators\footnote{We use the notation $A$ instead of $a$ used in \cite{MN}, in order to avoid confusion with the Atiyah--Bott $a$-classes.} in \cite{MN}. Consider the full flag Quot scheme correspondence diagram 
    \begin{equation}\label{eq: nested correspondence}
        \begin{tikzcd}
  & \Quot_{0,1,\dots,d} \arrow[ld, "q"'] \arrow[rd, "p"] &   \\
(C_1\times (B\mathbb{G}_m)_1)\times\cdots\times (C_d\times (B\mathbb{G}_m)_d) &                                    & \Quot_d,
\end{tikzcd}
    \end{equation}
    where $p$ denotes the usual forgetful morphism and $q$ records the supports of the successive quotients of the flags\footnote{For a full flag $V\to Q_1\to \ldots\to Q_d\to 0$, the morphism $q$ records the supports of $\ker(Q_1\twoheadrightarrow Q_2),\dots, \ker(Q_{d-1}\twoheadrightarrow Q_d), \, Q_d$ in this order.} and the line bundles $\CO(z_i)$. One can check that the composition of $A$-operators applied to the vacuum vector $|0\rangle\in \mathsf H^*(\Quot_0,\BQ)=\BQ$ is given by
    \begin{equation}\label{eq: A-operators}
        A_{k_1}\cdots A_{k_d}(\alpha_1\otimes\cdots\otimes\alpha_d)\,|0\rangle= p_*\Big(c_{k_1}(\CG_1)\cdots c_{k_d}(\CG_d)\cdot q^*(\alpha_1\otimes \cdots\otimes \alpha_d)\Big).
    \end{equation}
    On the other hand, the pullbacks of the bundles $\mathcal{G}_i$ defined in \cite[Equation (4)]{MN} to the full flag Quot scheme satisfy
    \begin{equation}\label{aa}
    \mathcal{G}_i=V_i-\CO(z_i)-\sum_{j=i+1}^d \CO_{\Delta_{ij}}(z_j)\in K(\Quot_{0,1,\dots,d}),
    \end{equation}
    where $V_i$ and $\CO_{\Delta_{ij}}$ denote the pullback of $V$ and the structure sheaf of the diagonal on the $(i, j)$-factors, respectively. Since \eqref{eq: nested correspondence} coincides with the diagram \cite[Proposition 2.2]{JL} giving the associativity of the CoHA-action, we can compute \eqref{eq: A-operators} using the shuffle product. 

    According to \cite[Theorem 1]{MN}, we have a Nakajima type decomposition 
    \[\mathsf H^4(\Quot_2(\CO_{\mathbb{P}^1}^{\oplus 3}),\BQ)=\mathsf W_{0,0}^4\oplus \mathsf W_{1,0}^2\oplus \mathsf W_{1,1}^{0}\oplus \mathsf W_{2,0}^0,
    \]
    where 
    \[
\mathsf W_{k_1,k_2}^n:=\textnormal{im}\Big(
    \mathsf H^n(\BP^1\times \BP^1,\BQ)_{\textnormal{Aut}(k_1,k_2)}\xrightarrow{A_{k_1}A_{k_2}}\mathsf H^{2(k_1+k_2)+n}(\Quot_2(\CO_{\BP^1}^{\oplus 3}),\BQ)
    \Big).
    \]
    Here the subscript $(-)_{\textnormal{Aut}(k_1,k_2)}$ denotes the vector space of coinvariants under the permutations in $\textnormal{Aut}(k_1,k_2)\subseteq \mathfrak S_2$. Since the $A$-operators commute, the operator $A_{k_1}A_{k_2}$ factors through coinvariants. By definition, we have
    \begin{align*}
        \mathsf W^4_{0,0}&=\mathrm{span}(A_0A_0(\omega\otimes \omega)),\\
        \mathsf W^2_{1,0}&=\mathrm{span}(A_1A_0(1\otimes \omega),\ A_1A_0(\omega\otimes 1)),\\
        \mathsf W^0_{1,1}&=\mathrm{span}(A_1A_1(1\otimes 1)),\\
        \mathsf W^0_{2,0}&=\mathrm{span}(A_2A_0(1\otimes 1)). 
    \end{align*} 
    Using \eqref{aa}, we compute $$c_1(\mathcal G_1)=-z_1-(\omega_1+\omega_2), \quad c_2(\mathcal G_1)= z_1^2+(z_1+z_2)(\omega_1+\omega_2), \quad c_1(\mathcal G_2)=-z_2.$$
    We can now easily compute the $A$-operators in terms of the shuffle products and monomial basis
    \begin{align*}
        A_0A_0(\omega\otimes\omega)
        &=e^\omega_0\star e^\omega_0 = a_1^2,\\
        A_1A_0(1\otimes \omega)
        &=-e^1_1\star e^\omega_0-e^\omega_0\star e^\omega_0=a_2-a_1f_2,\\
        A_1A_0(\omega\otimes 1)
        &=-e^\omega_1\star e^1_0-e^\omega_0\star e^\omega_0=-a_2,\\
        A_1A_1(1\otimes 1)
        &=e^1_1\star e^1_1+e^\omega_0\star e^1_1+e^1_0\star e^\omega_1=f_2^2-f_3,\\
        A_2A_0(1\otimes 1)
        &=e^1_2\star e^1_0+e^\omega_1\star e^1_0+e^1_1\star e^\omega_0+e^\omega_0\star e^1_1+e^1_0\star e^\omega_1=f_3. 
    \end{align*}
    Evidently, the Nakajima-type decomposition 
    \[
    \mathsf{H}^4(\Quot_2(\CO_{\mathbb{P}^1}^{\oplus 3}),\BQ)=\mathrm{span}(a_1^2)\oplus \mathrm{span}(a_2-a_1f_2,\ -a_2)\oplus \mathrm{span}(f_2^2-f_3)\oplus \mathrm{span}(f_3)
    \]
    gives a basis different from both the monomial basis and the shuffle basis. 
    
\subsection{Proof of Theorem \ref{thm: perverse filtration}}
Thanks to Corollary \ref{cor:coincide}, we may prove Theorem \ref{thm: perverse filtration} by comparing the perverse filtration with the $F$-filtration. We first reduce the proof of 
$$F_i \mathsf H^*(\Quot_d,\BQ)= P_{2i} \mathsf H^*(\Quot_d,\BQ) = P_{2i+1} \mathsf H^*(\Quot_d,\BQ)\quad \textnormal{for all}\quad i\geq 0,
$$
to a weaker statement that we assume for now:
\begin{equation}\label{eq: weaker P=F}
    F_i \mathsf H^*(\Quot_d,\BQ)\subseteq P_{2i} \mathsf H^*(\Quot_d,\BQ)\quad \textnormal{for all}\quad i\geq 0. 
\end{equation}
Proposition \ref{prop: associated graded} gives precise information about the dimensions for the $F$-filtration, namely,
\[
\sum_{d=0}^\infty \sum_i q^d u^i\dim_{\BQ} \gr^F_i \mathsf H^*(\Quot_d,\BQ)=\frac{(1+q)^{2g}(1+qu^1)^{2g}\cdots(1+qu^{r-1})^{2g}}{(1-q)^2(1-qu^1)^2\cdots (1-qu^{r-1})^2}.
\]
Since this formula is invariant under the change of variables $(q,u)\leftrightarrow (q u^{r-1},u^{-1})$, we have
\[
\dim_{\BQ} \gr^F_i \mathsf H^*(\Quot_d,\BQ) = \dim_{\BQ} \gr^F_{(r-1)d-i} \mathsf H^*(\Quot_d,\BQ)\quad \textnormal{for all}\quad i\geq 0. 
\]
Similarly, the relative Hard Lefschetz theorem implies 
\[
\dim_{\BQ} \gr^P_i \mathsf H^*(\Quot_d,\BQ) = \dim_{\BQ} \gr^P_{2(r-1)d-i} \mathsf H^*(\Quot_d,\BQ)\quad \textnormal{for all}\quad i\geq 0. 
\]
Combining these two symmetries together with \eqref{eq: weaker P=F}, we obtain
\[
\textnormal{codim}_{\BQ}(F_i)=\dim_{\BQ}(F_{(r-1)d-i-1})\leq \dim_{\BQ}(P_{2(r-1)d-2i-2})= \textnormal{codim}_{\BQ}(P_{2i+1}),
\]
where $\textnormal{codim}_{\BQ}(-)$ denotes the codimension of a given subspace in $\mathsf H^*(\Quot_d,\BQ)$. In other words, we have $\dim_{\BQ}(F_i)\geq \dim_{\BQ}(P_{2i+1})$. On the other hand, the inclusion \eqref{eq: weaker P=F} gives
$$F_i \mathsf H^*(\Quot_d,\BQ)\subseteq P_{2i} \mathsf H^*(\Quot_d,\BQ)\subseteq P_{2i+1} \mathsf H^*(\Quot_d,\BQ). 
$$
Therefore both of the above inclusions must be equalities. This identifies the two filtrations as in Theorem \ref{thm: perverse filtration}. Multiplicativity of the perverse filtration follows directly from that of the $F$-filtration. 

We now prove the inclusion in \eqref{eq: weaker P=F}. Since the $F$-filtration of $\Quot_d$ is defined as the surjective image of the $z$-degree filtration of $\Coh_d$, an element $\alpha\in F_i\mathsf H^m(\Quot_d,\BQ)$ can be represented as
\[
\alpha=\sum_{i_1+\cdots +i_d\leq i} \alpha_{\mathbf{i}}\, z_1^{i_1}\cdots z_d^{i_d}\in \big(\mathsf H^*(C_1\times\cdots\times C_d)[z_1,\dots, z_d]\big)^{\mathfrak{S}_d}
\]
where $\mathbf{i}=(i_1,\dots, i_d)$ and $\deg(\alpha_{\mathbf{i}})=m-2(i_1+\cdots+i_d)=m-2|\mathbf{i}|$. Using the primitive decomposition of $\mathsf H^*(C_1\times \cdots\times C_d,\BQ)$ with respect to the ample class $H:=\omega_1+\cdots+\omega_d$, we have
\begin{equation}\label{eq: primitive decomposition}
    \alpha_{\mathbf{i}}=\sum_{s=0}^d H^s \cdot \alpha_{\mathbf{i},s},\quad \alpha_{\mathbf{i},s}\in \mathsf H^{m-2s-2|\mathbf{i}|}_{\textnormal{prim}}(C_1\times \cdots\times C_d,\BQ). 
\end{equation} 
Note that $\sigma(\alpha_{\bf i})=\alpha_{\sigma({\bf i})},$ for all $\sigma\in \mathfrak S_d$. Since $H$ is an $\mathfrak{S}_d$-invariant ample class, the expression
\[
\alpha_s:=\sum_{i_1+\cdots+i_d\leq i}H^s\cdot \alpha_{\mathbf{i},s}\cdot z_1^{i_1}\cdots z_d^{i_d}
\] 
is also $\mathfrak{S}_d$-invariant, so it defines a cohomology class $\alpha_s \in F_i \mathsf H^m(\Quot_d,\BQ).$

In order to prove the inclusion \eqref{eq: weaker P=F}, it suffices to prove that $\alpha_s\in P_{2i}\mathsf H^m(\Quot_d,\BQ)$. For this, we use an explicit formula for the perverse filtration in terms of the base ample class. Fix a point $p\in C$. The ample line bundle $\CO(p_1+\cdots+p_d)$ on $C_1\times\cdots\times C_d$, whose first Chern class is $H$, descends to an ample line bundle on the base $C^{(d)}$ of the support morphism. By abuse of notation, we write $H$ also for the pullback to $\Quot_d$. This pullback is equal to $a_1$, but we do not need this fact. A result of de Cataldo--Migliorini \cite[Proposition 5.2.4]{dCM} then expresses the perverse filtration in terms of the cup product with $H$, i.e.,
\begin{equation}\label{eq: perverse convention}
    P_{2i} \mathsf H^m(\Quot_d,\BQ)=\sum_{s\geq 0}\Big(
\ker(H^{d+2i+s+1-m})\cap \textnormal{im}(H^{s})
\Big)\cap \mathsf H^m(\Quot_d,\BQ). 
\end{equation}
By definition, $\alpha_s\in \textnormal{im}(H^s)$ so it suffices to show $\alpha_s\in \ker(H^{d+2i+s+1-m})$. By the primitivity assumption on $\alpha_{\mathbf{i},s}$ and since $|\mathbf{i}|\leq i$, we obtain
\[
H^{d+2i+s+1-m}\cdot \alpha_s=
\sum_{i_1+\cdots+i_d\leq i}H^{d+2i+2s+1-m}\cdot \alpha_{\mathbf{i},s}\cdot z_1^{i_1}\cdots z_d^{i_d}=0.\] This completes the argument. \qedhere


\end{document}